\documentclass[10pt,a4paper]{article}
\usepackage{amsmath,amssymb,amsthm,mathtools,graphicx,geometry,enumitem,cite,hyperref}
\usepackage{tikz}
\usetikzlibrary{arrows.meta}
\hypersetup{hidelinks,pdfauthor={Liang Li and Shenghao Luo},pdftitle={Energy distribution and scattering for wave equations with inverse-power potentials}}
\newtheorem{theorem}{Theorem}[section]
\newtheorem{lemma}[theorem]{Lemma}\newtheorem{corollary}[theorem]{Corollary}
\newtheorem{proposition}[theorem]{Proposition}
\theoremstyle{remark}\newtheorem{remark}[theorem]{Remark}
\theoremstyle{plain}\newtheorem{mainresult}{Theorem}[section]\newtheorem{maincor}[mainresult]{Corollary}
\numberwithin{equation}{section}
\begin{document}
\title{Energy distribution and scattering for wave equations with inverse-power potentials}
\author{Liang Li$^{1}$ and Shenghao Luo$^{2}$\thanks{Corresponding author. \href{mailto:shenghaoluo1011@163.com}{\texttt{shenghaoluo1011@163.com}}}\\[5pt]
\normalsize $^{1}$College of Science, Shandong University of Aeronautics, Binzhou, Shandong\\
\normalsize $^{2}$Center for Applied Mathematics, Tianjin University, Tianjin}
\date{\normalsize July 2, 2026\qquad Revised December 21, 2026}
\maketitle
\begin{abstract}
In this work we consider wave equations with a repulsive inverse-power potential $|x|^{-s}$ in $\mathbb R^d$, where $d\ge3$ and $0<s<3/2$. We first extend the inward/outward energy theory for Coulomb waves to this class of potentials. In particular, for every $0<c<1$ the energy in the ball $|x|<c|t|$ tends to zero as $t\to\pm\infty$. This holds without radial symmetry for finite-energy solutions of the linear equation and for global energy-conserving strong solutions of the defocusing equation with power $1<\kappa\le(d+2)/(d-2)$.

We then combine local energy bounds with radial decay estimates to establish global radial Strichartz estimates for the linear equation, including a family of $L^2_tL^q_x$ bounds. For $3\le d\le5$, we prove global well-posedness of the defocusing equation for arbitrary finite-energy data throughout the range $1<\kappa\le(d+2)/(d-2)$. For radial data, we combine the Strichartz estimates with the decay of the nonlinear potential energy to prove scattering at the energy-critical power and for a range of subcritical powers depending on $s$. More precisely, the solutions converge in the energy space to linear waves with the same potential as $t\to\pm\infty$.

We also prove quantitative spacetime bounds for the subcritical powers in this range and for the energy-critical cubic equation in $d=4$. In particular, our bound for the cubic Coulomb equation in $d=3$ yields scattering without any additional weighted energy condition on the initial data.
\end{abstract}

\section{Introduction}
We consider real-valued solutions of the wave equation with inverse-power potential
\begin{equation}\label{orig:main-equation}
\begin{cases}
 \partial_t^2 u-\Delta u+\dfrac{u}{|x|^s}=-\eta |u|^{\kappa-1}u, & (x,t)\in\mathbb R^d\times\mathbb R,\quad s\in(0,3/2),\\
 u(\cdot,0)=u_0\in\mathcal H^1,\\ \partial_t u(\cdot,0)=u_1\in L^2,
\end{cases}
\end{equation}
in dimension $d\ge3$. Here $\eta\in\{0,1\}$ and
\[
 \mathcal H^1=\left\{u\in H^1_{\rm loc}:\int_{\mathbb R^d}\left(|\nabla u|^2+\frac{|u|^2}{|x|^s}\right)dx<\infty\right\},\quad
 \|u\|_{\mathcal H^1}^2=\int_{\mathbb R^d}\left(|\nabla u|^2+\frac{|u|^2}{|x|^s}\right)dx .
\]
The conserved energy is defined by
\[
 E(u,\partial_t u)=\int_{\mathbb R^d}\left(\tfrac12|\nabla u|^2+\tfrac12|\partial_t u|^2+\frac{|u|^2}{2|x|^s}+\frac{\eta}{\kappa+1}|u|^{\kappa+1}\right)dx=E(u_0,u_1),
\]
where we omit the nonlinear term for $\eta=0$. For $\eta=1$, finite energy also requires $u_0\in L^{\kappa+1}$.
To apply the free wave estimates on a bounded time interval $I$, we need to control $|x|^{-s}u$ in $L^1(I;L^2)$. On $|x|\ge1$ this follows from the potential energy, since $|x|^{-2s}\le |x|^{-s}$ there. Near the origin, our short-time estimate for radial waves uses $|x|^{-s}\in L^{2d/3}(B(0,1))$, which holds precisely when $s<3/2$ (Remark~\ref{orig:4.1-rem}). Without assuming radial symmetry, we choose $p>2$ sufficiently close to $2$ that $s<1+1/p$ and use $|x|^{-s}\in L^{dp/(p+1)}(B(0,1))$ in Section~2.

The linear wave group for $-\Delta+|x|^{-s}$ acts isometrically on $\mathcal H^1\times L^2$, as we recall in Section~1.1. For $\eta=1$ in \eqref{orig:main-equation}, we assume $1<\kappa\le\kappa_e=(d+2)/(d-2)$ and write $F(u)=|u|^{\kappa-1}u$. By a strong finite-energy solution we mean a function $u$ such that $(u,\partial_t u)$ is continuous in $(\mathcal H^1\cap L^{\kappa+1})\times L^2$, $F(u)\in L^1_{t,\rm loc}L_x^2$, and $u$ satisfies the Duhamel formula for this wave group. For $3\le d\le5$, Proposition~\ref{orig:prop-global} gives global well-posedness for data in $(\mathcal H^1\cap L^{\kappa+1})\times L^2$ without any radial symmetry assumption.

\subsection{Background}
\paragraph{The linear operator.}
Since $2s<d$, the nonnegative potential $|x|^{-s}$ belongs to $L^2_{\rm loc}(\mathbb R^d)$. We define $-\Delta+|x|^{-s}$ as the self-adjoint operator associated with the closure of the nonnegative quadratic form
$\langle(-\Delta+|x|^{-s})\varphi,\varphi\rangle$ on $C_c^\infty(\mathbb R^d)$. We denote this Friedrichs realization by $H_s$ (see Reed--Simon~\cite[Theorem~X.23]{r37}). Its form domain is $D(H_s^{1/2})=L^2\cap\mathcal H^1$. The wave group preserves $\|H_s^{1/2}u_0\|_2^2+\|u_1\|_2^2$ on $D(H_s^{1/2})\times L^2$ and hence extends by density to an isometry on $\mathcal H^1\times L^2$. Indeed, take a smooth cutoff $\chi_R$ equal to one on $|x|\le R$, supported in $|x|<2R$, with $|\nabla\chi_R|\lesssim R^{-1}$. For $\varphi\in\mathcal H^1$,
\[
 \|\varphi\nabla\chi_R\|_2^2
 \lesssim R^{s-2}\int_{R<|x|<2R}|x|^{-s}|\varphi(x)|^2\,dx\longrightarrow0
 \qquad(R\to\infty).
\]
By dominated convergence, $\|(1-\chi_R)\nabla \varphi\|_2+\||x|^{-s/2}(1-\chi_R)\varphi\|_2\to0$ as $R\to\infty$. Thus $\chi_R \varphi\in L^2\cap\mathcal H^1$ converges to $\varphi$ in $\mathcal H^1$.

\paragraph{Classical wave equation.} Defocusing nonlinear wave equations
\[
 \partial_t^2 u-\Delta u=-|u|^{\kappa-1}u
\]
have been extensively studied. At the energy-critical power $\kappa=1+4/(d-2)$ in $d\ge3$, finite-energy solutions exist globally and scatter in both time directions. We refer the reader to \cite{r2,r3,r11,r13,r15,r17,r32,r33,r34,r40} and the references therein. The energy-subcritical and energy-supercritical cases have also been studied. For certain powers in these ranges, depending on the dimension, a uniform bound on the critical Sobolev norm throughout the lifespan implies global existence and scattering. See \cite{r7,r8,r9,r19,r20,r24,r38,r41,r44} and the references therein.

\paragraph{Wave equation with Coulomb potential.} Much less is known for the wave equation with a Coulomb potential
\[
 \partial_t^2 u-\Delta u+\frac{1}{|x|}u=-\eta F(u).
\]
In our earlier work with Shen~\cite{r23}, we described the asymptotic energy distribution of finite-energy solutions of the linear Coulomb equation in $d\ge3$. We also related the scattering profiles of a class of radial linear Coulomb waves to solutions of a one-dimensional Klein--Gordon equation.

For $\eta=1$, we combined radial Strichartz estimates with the decay of $\|u(t)\|_{\kappa+1}$ to show that radial finite-energy solutions are global and scatter in both time directions to linear Coulomb waves when $3\le d\le5$ and $1+4/(d-1)<\kappa\le1+4/(d-2)$. We also proved scattering at the conformal power $\kappa=7/3$ for $d=4$. For $d=3$ and $\kappa=3$, we proved scattering under an additional weighted energy condition on the initial data (see \cite[Proposition~8.3]{r23}).

\paragraph{Wave equation with inverse-square potential.} We next consider the wave equation
\[
 \partial_t^2 u-\Delta u+\frac{a}{|x|^2}u=0,\qquad a>-\frac{(d-2)^2}{4}.
\]
This linear equation arises in the study of wave propagation on conic manifolds~\cite{r5}. Planchon, Stalker and Tahvildar-Zadeh~\cite{r36} obtained generalized Strichartz estimates for the linear equation with radial initial data. Burq, Planchon, Stalker and Tahvildar-Zadeh~\cite{r4} removed the radial symmetry assumption and obtained well-posedness results for semilinear wave equations with inverse-square potential. Using the asymptotic behavior of Bessel functions and estimates for the Hankel transform, Miao--Zhang--Zheng~\cite{r29} enlarged the range of admissible pairs in \cite{r4,r36} at the cost of angular regularity, and extended the well-posedness results in \cite{r36}.

For the equation with right-hand side $|u|^\kappa$, Dai--Fang--Wang~\cite{r6} proved long-time existence for small initial data. Miao--Murphy--Zheng~\cite{r26} considered the energy-critical equation with right-hand side $\pm |u|^{4/(d-2)}u$ for $d=3,4$. Under their lower bound on $a$, they proved global existence and scattering for all data in the energy space in the defocusing case and for data below the threshold of \cite[Theorem~1.2]{r26} in the focusing case. Miao--Shen--Zhao~\cite{r28} gave a scattering result for radial initial data in a weighted energy space in the defocusing energy-subcritical case. For the linear equation, Mizutani~\cite{r30} proved that the wave operators
\[
 \mathop{\rm s\! -\! lim}_{t\to\pm\infty} \vec S_0(-t)\vec S_a(t)
\]
exist in $\dot H^1\times L^2$ for all $a>-(d-2)^2/4$. Here $\vec S_a(t)$ denotes the wave group on $\dot H^1\times L^2$ for the potential $a|x|^{-2}$, and $\vec S_0(t)$ is the free wave group. Thus linear waves with an inverse-square potential can be approximated by free waves in the energy space. Li--Miao--Zhao~\cite{r25} established soliton resolution for radial solutions bounded in the energy space for the focusing energy-critical equation with right-hand side $|u|^{4/(d-2)}u$. Their result applies in all $d\ge3$ for $a>0$ such that $\sqrt{(d-2)^2+4a}$ is an odd integer greater than two.

\paragraph{Motivation.} At $s=0$ we recover the Klein--Gordon equation, for which the group velocity has magnitude $|\xi|/\sqrt{1+|\xi|^2}<1$. At $s=2$ the linear waves are asymptotic to free waves in the energy space~\cite{r30}. For intermediate values of $s$, we ask how much energy can remain in the ball $|x|<c|t|$ as $|t|\to\infty$, where $0<c<1$. For $0<s<3/2$, the half-line estimates of Fan and Shen~\cite{fs} imply that the energy in this ball tends to zero as $t\to\pm\infty$ for every finite-energy solution of the linear equation (see the discussion following Theorem~\ref{orig:thm-energy}). Without assuming radial symmetry, we prove the same decay for global energy-conserving strong solutions of the defocusing equation with $1<\kappa\le\kappa_e$.

For radial data in $3\le d\le5$, we determine a range of powers $\kappa$ for which finite energy implies scattering to linear waves with the same potential. This range depends on $s$. In particular, we remove the weighted energy condition for the cubic Coulomb equation in $d=3$.

\subsection{Notation}
We write $A\lesssim B$ if $A\le CB$ for some constant $C>0$, and $A\sim B$ if $A\lesssim B$ and $B\lesssim A$. Subscripts indicate the dependence of the implicit constants.

\paragraph{Energy densities.} We denote the total energy density by $e(x,t)$, where
\[
 e(x,t)=\frac12|\nabla u|^2+\frac12|\partial_t u|^2+\frac12\frac{|u|^2}{|x|^s}+\frac{\eta}{\kappa+1}|u|^{\kappa+1}.
\]
To define the inward/outward energy, we first write
\[
 \mathbf{L}u=\frac{x}{|x|}\cdot\nabla u+\frac{d-1}{2}\frac{u}{|x|},\qquad \mathbf{L}_\pm u=\mathbf{L}u\pm \partial_t u.
\]
By Hardy's inequality, $\mathbf{L}u,\mathbf{L}_\pm u\in C(\mathbb R;L^2(\mathbb R^d))$ as long as $(u,\partial_t u)\in C(\mathbb R;\dot H^1(\mathbb R^d)\times L^2(\mathbb R^d))$. The following lemma relates $\|\mathbf{L}u\|_2$ to $\|\partial_r u\|_2$ and gives the boundary terms on an annulus.

\begin{lemma}[see Shen~{\cite{r42,r43}}]\label{orig:radial-L}
Assume $d\ge3$ and $u\in\dot H^1(\mathbb R^d)$. Then
\[
 \int_{\mathbb R^d}\left(|\mathbf{L}u|^2+\frac{(d-1)(d-3)}4\frac{|u|^2}{|x|^2}\right)dx=\int_{\mathbb R^d}|\partial_r u|^2\,dx.
\]
More generally, for $0\le a<b\le+\infty$,
\begin{align*}
 &\int_{a<|x|<b}\left(|\mathbf{L}u|^2+\frac{(d-1)(d-3)}4\frac{|u|^2}{|x|^2}\right)dx\\
 &=\int_{a<|x|<b}|\partial_r u|^2\,dx+\frac{d-1}{2b}\int_{|x|=b}|u|^2\,d\sigma(x)-\frac{d-1}{2a}\int_{|x|=a}|u|^2\,d\sigma(x).
\end{align*}
We omit the term on $|x|=a$ when $a=0$ and the term on $|x|=b$ when $b=+\infty$.
\end{lemma}

We can now define the inward and outward energy densities $e_-$ and $e_+$ by
\[
 e_{\mp}(x,t)=\frac14|\mathbf{L}_\pm u(x,t)|^2+\frac12 e'(x,t).
\]
Here $e'(x,t)$ is the non-directional energy density defined by
\[
 e'(x,t)=\frac12|\not\!\nabla u|^2+\frac{(d-3)(d-1)}{8}\frac{|u|^2}{|x|^2}
       +\frac12\frac{|u|^2}{|x|^s}+\frac{\eta}{\kappa+1}|u|^{\kappa+1},
\]
and $\not\!\nabla u$ is the tangential component of $\nabla u$ on the sphere of radius $|x|$,
\[
 \not\!\nabla u=\nabla u-\left(\frac{x}{|x|}\cdot\nabla u\right)\frac{x}{|x|}=\nabla u-\frac{x}{|x|}\,\partial_r u.
\]
\paragraph{Inward/outward energy.} For each time $t$, we write $E_\pm(t)=\int_{\mathbb R^d}e_\pm(x,t)\,dx$ and, for a radially symmetric region $\Sigma$, $E_\pm(\Sigma;t)=\int_\Sigma e_\pm(x,t)\,dx$. For an annulus we write
\[
 E_\pm(r_1,r_2;t)=E_\pm(\{x:r_1<|x|<r_2\};t)=\int_{r_1<|x|<r_2}e_\pm(x,t)\,dx.
\]
In view of Lemma~\ref{orig:radial-L}, we have
\begin{align*}
 E_-(0,R;t)+E_+(0,R;t)&\ge\int_{|x|<R}e(x,t)\,dx,\\
 E_-(R,+\infty;t)+E_+(R,+\infty;t)&\le\int_{|x|>R}e(x,t)\,dx,\\
 E_-(t)+E_+(t)&=E.
\end{align*}
\paragraph{Morawetz density.} We set
\[
 M(x,t)=\frac{|\not\!\nabla u|^2}{2|x|}+\frac{(d-3)(d-1)}8\frac{|u|^2}{|x|^3}+\frac{s}{4}\frac{|u|^2}{|x|^{s+1}}+\frac{\eta(d-1)(\kappa-1)}{4(\kappa+1)}\frac{|u|^{\kappa+1}}{|x|}.
\]
\paragraph{Linear propagation operator.} For the solution $u$ of \eqref{orig:main-equation} with $\eta=0$, we write
\[
 S_P(t)(u_0,u_1)=u(t),\qquad \vec S_P(t)(u_0,u_1)=(u(t),\partial_t u(t)).
\]

\subsection{Main Results}
The first main theorem describes how the energy splits into its inward and outward parts as $t\to\pm\infty$. We then establish radial Strichartz estimates for the linear equation and apply them to scattering for the defocusing equation.

\begin{mainresult}[Energy distribution]\label{orig:thm-energy}
Let $u$ solve \eqref{orig:main-equation}. For $\eta=0$, assume that $u$ has finite energy. For $\eta=1$, assume that $1<\kappa\le(d+2)/(d-2)$ and that $u$ is a global, energy-conserving strong solution. Then the following statements hold.
\begin{enumerate}[label=(\alph*)]
\item The inward energy $E_-(t)$ is nonincreasing and satisfies
\[ \lim_{t\to-\infty}E_-(t)=E,\qquad \lim_{t\to+\infty}E_-(t)=0.\]
\item The outward energy $E_+(t)$ is nondecreasing and satisfies
\[ \lim_{t\to-\infty}E_+(t)=0,\qquad \lim_{t\to+\infty}E_+(t)=E.\]
\item The non-directional energy converges to zero in both time directions:
\[ \lim_{t\to\pm\infty}\int_{\mathbb R^d}e'(x,t)\,dx=0.\]
\item Given any $c\in(0,1)$, we have
\[ \lim_{t\to\pm\infty}\int_{|x|<c|t|}e(x,t)\,dx=0.\]
\end{enumerate}
\end{mainresult}
For $\eta=0$, the limits in (a)--(d) also follow from the half-line estimates of Fan and Shen~\cite{fs} (Corollary~2.12 and Proposition~2.13 in \href{https://arxiv.org/abs/2505.12838v1}{arXiv:2505.12838v1}). Let $\Pi_\ell$ denote the orthogonal projection in the angular variable onto the spherical harmonics of degree $\ell$. For $r=|x|$, the half-line equation for $r^{(d-1)/2}\Pi_\ell u$ has potential
\[
 r^{-s}+\lambda_\ell r^{-2},\qquad
 \lambda_\ell=\ell(\ell+d-2)+(d-1)(d-3)/4.
\]
The half-line estimates give the stated limits for $\sum_{\ell=0}^{N}\Pi_\ell u$. By orthogonality and conservation of energy,
\[
 \sup_{t\in\mathbb R}\sum_{\ell>N}E(\Pi_\ell u(t),\Pi_\ell\partial_t u(t))
 =\sum_{\ell>N}E(\Pi_\ell u_0,\Pi_\ell u_1)\longrightarrow0
 \quad(N\to\infty).
\]
For part (d), Lemma~\ref{orig:radial-L} gives
\[
 \int_{|x|<R}e(x,t)\,dx
 =E_-(0,R;t)+E_+(0,R;t)-\frac{d-1}{4R}\int_{|x|=R}|u|^2\,d\sigma .
\]
In the nonlinear equation, $|u|^{\kappa-1}u$ generally couples the different spherical harmonics. In Section~\ref{orig:sec3} we adapt the inward/outward energy argument of Li, Luo and Shen~\cite[Chapter~3]{r23} to the potential $|x|^{-s}$ and treat both equations directly in $\mathbb R^d$.

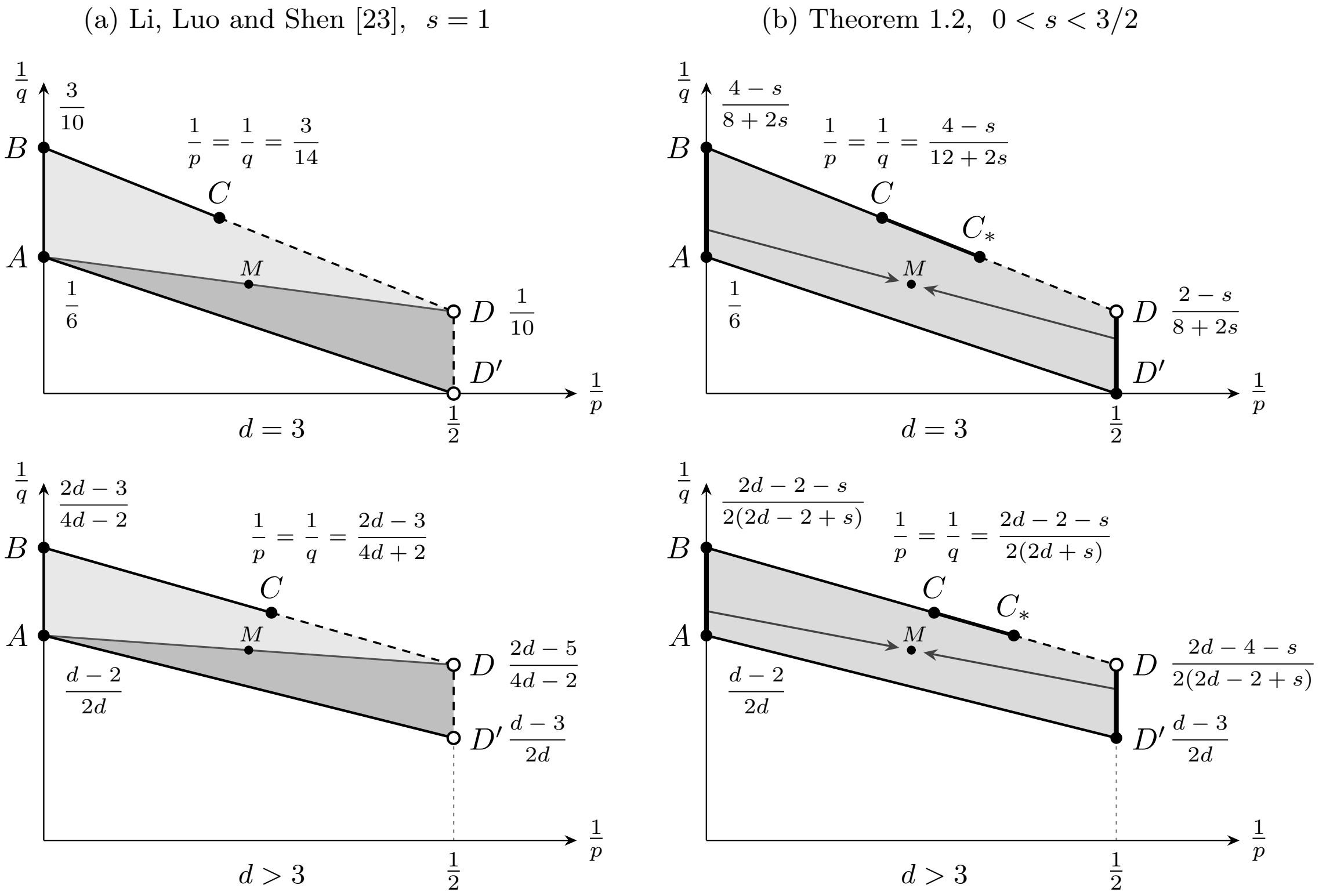
\begin{figure}[!t]
\centering
\begin{tikzpicture}[
    x=1pt,y=1pt,
    every node/.style={inner sep=0pt,outer sep=0pt},
    axis/.style={line width=.45pt,-{Stealth[length=4pt,width=3.4pt]}},
    edge/.style={line width=.82pt,line cap=round,line join=round},
    omitted/.style={line width=.67pt,dash pattern=on 2.7pt off 2.2pt},
    interp/.style={line width=.64pt,black!74,shorten >=4pt,
      -{Stealth[length=4.5pt,width=3.8pt]}},
    coord/.style={font=\scriptsize},
    marker/.style={circle,fill=black,minimum size=3.85pt}
  ]
  \def\scaleXY{266}
  \node at (79,266) {\small (a) Li, Luo and Shen~\cite{r23}, \ $s=1$};
  \node at (294,266) {\small (b) Theorem~\ref{orig:thm-linear}, \ $0<s<3/2$};
  \foreach \dimn/\rise in {3/145,4/0}{
    \foreach \newside/\offset in {0/0,1/215}{
      \begin{scope}[xshift=\offset pt,yshift=\rise pt]
        \pgfmathsetmacro{\yA}{\scaleXY*(\dimn-2)/(2*\dimn)}
        \pgfmathsetmacro{\yB}{\scaleXY*(2*\dimn-3)/(4*\dimn-2)}
        \pgfmathsetmacro{\xyC}{\scaleXY*(2*\dimn-3)/(4*\dimn+2)}
        \pgfmathsetmacro{\xStar}{\scaleXY*(\dimn-1)/(2*\dimn)}
        \pgfmathsetmacro{\yD}{\scaleXY*(2*\dimn-5)/(4*\dimn-2)}
        \pgfmathsetmacro{\yDprime}{\scaleXY*(\dimn-3)/(2*\dimn)}
        \coordinate (A) at (0,\yA);
        \coordinate (B) at (0,\yB);
        \coordinate (C) at (\xyC,\xyC);
        \coordinate (Cs) at (\xStar,{2*\xStar-\scaleXY/2});
        \coordinate (D) at ({\scaleXY/2},\yD);
        \coordinate (Dprime) at ({\scaleXY/2},\yDprime);
        \coordinate (M) at ({\scaleXY/4},{(\yA+\yD)/2});
        \ifnum\newside=0
          \fill[black!9] (A)--(B)--(D)--cycle;
          \fill[black!25] (A)--(D)--(Dprime)--cycle;
          \draw[black!68,line width=.6pt] (A)--(D);
        \else
          \fill[black!14] (A)--(B)--(D)--(Dprime)--cycle;
          \pgfmathsetmacro{\deltaY}{(\yD-\yDprime)/3}
          \draw[interp] (0,{\yA+\deltaY})--(M);
          \draw[interp] ({\scaleXY/2},{\yD-\deltaY})--(M);
        \fi
        \fill (M) circle[radius=1.45pt];
        \node[font=\scriptsize,above=2.9pt,xshift=1pt] at (M) {$M$};
        \ifnum\dimn>3
          \draw[black!50,line width=.42pt,dash pattern=on 1.1pt off 1.6pt]
             (Dprime)--({\scaleXY/2},0);
        \fi
        \draw[axis] (0,0)--(173,0) node[right=3pt] {$\frac1p$};
        \ifnum\dimn=3
          \draw[axis] (0,0)--(0,101) node[left=4pt] {$\frac1q$};
          \node[font=\small] at (74,-11) {$d=3$};
        \else
          \draw[axis] (0,0)--(0,116) node[left=4pt] {$\frac1q$};
          \node[font=\small] at (74,-11) {$d>3$};
        \fi
        \node[below=4pt] at ({\scaleXY/2},0) {$\frac12$};
        \draw[edge] (Dprime)--(A)--(B)--(C);
        \ifnum\newside=0
          \draw[omitted] (C)--(D)--(Dprime);
          \draw[fill=white,line width=.75pt] (Dprime) circle[radius=1.95pt];
        \else
          \draw[edge,line width=1.55pt] (A)--(B) (Dprime)--(D);
          \draw[edge,line width=1.18pt] (C)--(Cs);
          \draw[omitted] (Cs)--(D);
          \node[marker] at (Cs) {};
          \node[marker] at (Dprime) {};
          \node[above=4.8pt] at (Cs) {$C_*$};
        \fi
        \foreach \P in {A,B,C} \node[marker] at (\P) {};
        \draw[fill=white,line width=.75pt] (D) circle[radius=1.95pt];
        \node[left=5pt] at (A) {$A$};
        \node[left=5pt] at (B) {$B$};
        \node[above=4.8pt] at (C) {$C$};
        \node[right=5pt] at (D) {$D$};
        \ifnum\dimn=3
          \node[anchor=south west,xshift=5pt,yshift=3.5pt] at (Dprime) {$D'$};
          \node[coord,anchor=north west,yshift=-8pt,xshift=6pt] at (A) {$\displaystyle\frac16$};
          \ifnum\newside=0
            \node[coord,anchor=south west,yshift=6pt,xshift=4pt] at (B) {$\displaystyle\frac3{10}$};
            \node[coord,above=16pt,xshift=11pt] at (C) {$\displaystyle\frac1p=\frac1q=\frac3{14}$};
            \node[coord,right=17pt] at (D) {$\displaystyle\frac1{10}$};
          \else
            \node[coord,anchor=south west,yshift=6pt,xshift=4pt] at (B) {$\displaystyle\frac{4-s}{8+2s}$};
            \node[coord,above=16pt,xshift=11pt] at (C) {$\displaystyle\frac1p=\frac1q=\frac{4-s}{12+2s}$};
            \node[coord,right=17pt] at (D) {$\displaystyle\frac{2-s}{8+2s}$};
          \fi
        \else
          \node[right=5pt] at (Dprime) {$D'$};
          \node[coord,anchor=north west,yshift=-10pt,xshift=6pt] at (A) {$\displaystyle\frac{d-2}{2d}$};
          \node[coord,right=17pt] at (Dprime) {$\displaystyle\frac{d-3}{2d}$};
          \ifnum\newside=0
            \node[coord,anchor=south west,yshift=6pt,xshift=4pt] at (B) {$\displaystyle\frac{2d-3}{4d-2}$};
            \node[coord,above=16pt,xshift=22pt] at (C) {$\displaystyle\frac1p=\frac1q=\frac{2d-3}{4d+2}$};
            \node[coord,right=17pt] at (D) {$\displaystyle\frac{2d-5}{4d-2}$};
          \else
            \node[coord,anchor=south west,yshift=6pt,xshift=4pt] at (B) {$\displaystyle\frac{2d-2-s}{2(2d-2+s)}$};
            \node[coord,above=16pt,xshift=22pt] at (C) {$\displaystyle\frac1p=\frac1q=\frac{2d-2-s}{2(2d+s)}$};
            \node[coord,right=17pt] at (D) {$\displaystyle\frac{2d-4-s}{2(2d-2+s)}$};
          \fi
        \fi
      \end{scope}
    }
  }
\end{tikzpicture}%
\caption[Radial Strichartz estimates in reciprocal coordinates]{Global radial Strichartz estimates in the $(1/p,1/q)$ plane (schematic). In (a), the argument in~\cite[Section~7.3]{r23} first gives the estimates in the dark triangle $ADD'$ for $p>2$. Interpolation between $[A,D)$ and the points $B$ and $C$ then gives the estimates in the lighter region of $ABD$. In (b), we interpolate between $AB$ ($p=\infty$) and the new segment $[D',D)$ ($p=2$) to cover the whole interior. The arrows illustrate this at the midpoint $M$ of $AD$. On $AD'$, $1/p+d/q=(d-2)/2$. Along $BD$, weighted radial interpolation and the Morawetz estimate extend the range from $C$ to $C_*$, where $p=2+(1+s)/(d-1)$. Solid boundary segments and filled points are included.}\label{orig:region}
\end{figure}

\begin{mainresult}[Strichartz estimates for radial solutions]\label{orig:thm-linear}
Let $d\ge3$, $0<s<3/2$ and $2\le p,q\le\infty$ with $1/p+d/q\ge(d-2)/2$. Suppose that
\[
 \frac2p+\frac{2d-2+s}{q}<d-1-\frac s2
\]
or that
\[
 \frac2p+\frac{2d-2+s}{q}=d-1-\frac s2,\qquad p\ge 2+\frac{1+s}{d-1}.
\]
Then the solution of
\begin{equation}\label{orig:forced-linear}
 \begin{cases}\partial_t^2 u-\Delta u+u/|x|^s=f,&(x,t)\in\mathbb R^d\times\mathbb R,\\
 (u(\cdot,0),\partial_t u(\cdot,0))=(u_0,u_1)\in\mathcal H^1\times L^2\end{cases}
\end{equation}
with radial initial data $(u_0,u_1)$ and radial $f\in L_t^1L_x^2$ satisfies
\[ \|u\|_{L_t^p L_x^q(\mathbb R\times\mathbb R^d)}\lesssim_{d,s,p,q}
 \|(u_0,u_1)\|_{\mathcal H^1\times L^2}+\|f\|_{L_t^1 L_x^2(\mathbb R\times\mathbb R^d)}. \]
\end{mainresult}
For $s=1$, Theorem~\ref{orig:thm-linear} extends the estimates of Li, Luo and Shen~\cite[Proposition~7.2]{r23} to $[D',D)$ and $(C,C_*]$ in Figure~\ref{orig:region}. The summation over the exterior annuli in~\cite{r23} required $p>2$. We retain the local energy in the radial Sobolev estimate on each annulus and integrate it in time before summing. This gives the global estimates on $[D',D)$, where $p=2$. In particular, we obtain the estimate at $D'$, the only new point on the free wave scaling line $AD'$.

To reach $C_*$ on $BD$, we choose $p$ and $q$ so that $p(1/2+1/q)=2$. The $p$-th power of \eqref{orig:annular-interpolation} then contains the square of the local $L^2$ norm. At $p=2+(1+s)/(d-1)$, the resulting weight $|x|^{-(d-1)(p-2)}$ is exactly the Morawetz weight $|x|^{-1-s}$.

For $d=3$ and $s=1$, $[D',D)$ corresponds to $(2,q)$ with $10<q\le\infty$, and $C_*$ to $(3,6)$. At $D$, where $(p,q)=(2,10)$, we obtain a finite-time estimate with a logarithmic loss (Section~\ref{orig:p-two-section}). The range of $q$ for $p=\infty$ is sharp (see Remark~\ref{orig:necessary-radial}).
\pagebreak[3]

For comparison with the Coulomb case in~\cite{r23}, we first consider scattering above the conformal power $1+4/(d-1)$. The interpolation in Section~\ref{orig:scattering-interpolation} also requires $(1/\kappa,1/(2\kappa))$ to lie strictly below the line through $B$ and $D$ in Figure~\ref{orig:region}(b). Equivalently,
\[
 \kappa>\kappa_*,\qquad \kappa_*=1+\frac{4+2s}{2d-2-s}=\frac{2d+2+s}{2d-2-s}.
\]
The exponent $\kappa_*$ increases with $s$ and equals the conformal power at $s=2(d-1)/(d+1)$.
\begin{mainresult}[Scattering for the defocusing equation]\label{orig:thm-scattering}
Assume $3\le d\le5$ and
\[
\begin{cases}
 \kappa\in\big(1+\frac4{d-1},1+\frac4{d-2}\big],&0<s<\frac{2(d-1)}{d+1},\\[2pt]
 \kappa\in\big(1+\frac{4+2s}{2d-2-s},1+\frac4{d-2}\big],&\frac{2(d-1)}{d+1}\le s<\frac32.
\end{cases}
\]
Let $(u_0,u_1)\in\mathcal H^1\times L^2$ be radial initial data. Then the solution to the defocusing wave equation with inverse-power potential
\begin{equation}\label{orig:defocus}
 \begin{cases}\partial_t^2 u-\Delta u+u/|x|^s=-|u|^{\kappa-1}u,&(x,t)\in\mathbb R^d\times\mathbb R,\\
 (u(\cdot,0),\partial_t u(\cdot,0))=(u_0,u_1)\end{cases}
\end{equation}
is globally defined and scatters in both time directions. More precisely, there are finite-energy solutions $u^\pm$ of $(\partial_t^2+H_s)u^\pm=0$ such that
\[ \lim_{t\to\pm\infty}\|(u(t),\partial_t u(t))-(u^\pm(t),\partial_t u^\pm(t))\|_{\mathcal H^1\times L^2}=0. \]
\end{mainresult}
For the powers in Theorem~\ref{orig:thm-scattering}, Corollary~\ref{orig:radial-embedding} and Sobolev embedding give $u_0\in L^{\kappa+1}$ for every radial $u_0\in\mathcal H^1$.

In fact, the interpolation argument applies throughout the range $\max\{2,\kappa_*\}<\kappa\le\kappa_e$. For $d=3,4$ and $0<s<2(d-1)/(d+1)$ this range extends below the conformal power. For instance, when $d=3$ and $s=1/2$, we also obtain scattering for $17/7<\kappa\le3$. Cases~(ii) and~(iii) below also include the lower endpoint $\kappa=\max\{2,\kappa_*\}$.
\begin{maincor}\label{orig:ext-scattering}
Let $3\le d\le5$, $0<s<3/2$, and let $(u_0,u_1)\in\mathcal H^1\times L^2$ be radial. In each of the following cases, the solution $u$ of \eqref{orig:defocus} is global and scatters as in Theorem~\ref{orig:thm-scattering}.
\begin{enumerate}[label=(\roman*)]
\item $\max\{2,\kappa_*\}<\kappa\le \kappa_e$;
\item $\kappa=2$ for $d=4$, $0<s<2/3$, or for $d=5$, $0<s<4/3$;
\item $\kappa=\kappa_*$ for $d=3$, $1\le s<3/2$.
\end{enumerate}
In all three cases $u\in L^\kappa(\mathbb R;L^{2\kappa})$. If $\kappa<\kappa_e$, then
\[
 \int_{\mathbb R}\|u(t)\|_{2\kappa}^\kappa\,dt\lesssim_{d,s,\kappa} E^{\kappa/2}.
\]
\end{maincor}
For the subcritical powers in (i) and (ii), we combine the integrated local energy estimate with radial estimates on dyadic annuli. In (iii) we use the Morawetz weight $|x|^{-1-s}$. The quantitative bound also holds at the energy-critical power $\kappa=3$ in $d=4$ (see Remark~\ref{rem:quadratic-cubic}).

Let us return to the Coulomb case $s=1$. For $d=3$, Corollary~\ref{orig:ext-scattering}\,(iii) gives scattering for all radial finite-energy solutions of the cubic equation and thus removes the weighted energy condition imposed by Li, Luo and Shen~\cite[Proposition~8.3]{r23}.
For $d=4$, the scattering range extends from $7/3\le\kappa\le3$ in~\cite[Section~8.2]{r23} to $11/5<\kappa\le3$.
For $d=5$, we also obtain scattering for the quadratic equation $\kappa=2$, extending the range $2<\kappa\le7/3$ in~\cite[Theorem~1.7]{r23}.

\subsection{Structure of this paper}
After the preliminaries in Section~\ref{orig:preliminary}, we derive local energy bounds in Section~\ref{orig:sec3} and use them in Sections~\ref{orig:sec-strichartz} and~\ref{orig:sec5} to prove radial Strichartz estimates and scattering. In Appendix~A we prove the Morawetz identity, and in Appendix~B we rule out energy concentration at the critical power.

\section{Preliminary Results}\label{orig:preliminary}
\begin{lemma}[Pointwise estimate]\label{orig:pointwise}
Assume $d\ge3$. All radial $\dot H^1(\mathbb R^d)$ functions $u$ satisfy
\begin{equation}\label{orig:2.1}
 |u(r)|\lesssim_d r^{-(d-2)/2}\|u\|_{\dot H^1},\qquad r>0.
\end{equation}
\end{lemma}
For $d=3$, see Kenig--Merle~\cite{r18}. Shen~\cite{r45} gives a proof for all $d\ge3$.
For radial $u\in\mathcal H^1$, the potential energy $\int |x|^{-s}|u|^2\,dx$ gives additional decay at infinity.

\begin{corollary}[Improved decay estimate]\label{orig:improved-decay}
Let $u\in\mathcal H^1(\mathbb R^d)$ be radial. Then
\begin{equation}\label{orig:2.2}
 |u(r)|\lesssim_d r^{-(2d-2-s)/4}\|u\|_{\mathcal H^1(\mathbb R^d)},\qquad r>0.
\end{equation}
\end{corollary}
\begin{proof}
By \eqref{orig:2.1} it suffices to consider $r>1$. The radial profile belongs to $H^1_{\rm loc}((0,\infty))$, so for $r<\rho<r+r^{s/2}\le 2r$ we have
\[
 u(\rho)-u(r)=\int_r^\rho(\partial_r u)(\sigma)\,d\sigma .
\]
\begin{itemize}
\item If $|u(\rho)|\ge |u(r)|/2$ for every $r<\rho<r+r^{s/2}$, then
\[
 r^{d-1-s/2}|u(r)|^2
 =r^{d-1-s}r^{s/2}|u(r)|^2
 \lesssim_d\int_{r<|x|<r+r^{s/2}}\frac{|u(x)|^2}{|x|^s}\,dx\le\|u\|_{\mathcal H^1}^2.
\]
\item Otherwise, choose $\rho\in(r,r+r^{s/2})$ with $|u(\rho)|<|u(r)|/2$. Then
\begin{align*}
 |u(r)|&\lesssim |u(r)-u(\rho)|\le\int_r^\rho |(\partial_r u)(\sigma)|\,d\sigma\\
 &\le (\rho-r)^{1/2}r^{-(d-1)/2}
 \left(\int_r^\rho \sigma^{d-1}|(\partial_r u)(\sigma)|^2\,d\sigma\right)^{1/2}\\
 &\lesssim_d r^{s/4-(d-1)/2}\|\nabla u\|_2
 \le r^{-(2d-2-s)/4}\|u\|_{\mathcal H^1}.\qedhere
\end{align*}
\end{itemize}
\end{proof}

\begin{corollary}\label{orig:radial-embedding}
Let $q_s=2+4s/(2d-2-s)$. If $u\in\mathcal H^1(\mathbb R^d)$ is radial, then
\begin{equation}\label{orig:2.3}
 \|u\|_{L^{q_s}(\mathbb R^d)}\lesssim_d\|u\|_{\mathcal H^1}.
\end{equation}
In addition, for $q_s\le q\le\infty$ and $R>0$ we have
\begin{equation}\label{orig:2.4}
 \|u\|_{L^q(\{|x|>R\})}\lesssim_d
 R^{-\frac{2d-2-s}{4}(1-q_s/q)}\|u\|_{\mathcal H^1}.
\end{equation}
\end{corollary}
\begin{proof}
Raising \eqref{orig:2.2} to the power $q_s-2$ and using $(2d-2-s)(q_s-2)/4=s$, we obtain
\[
 |u(x)|^{q_s-2}\lesssim_d |x|^{-s}\|u\|_{\mathcal H^1}^{q_s-2}.
\]
Hence
\[
 \int_{\mathbb R^d}|u|^{q_s}\,dx
 \lesssim_d \|u\|_{\mathcal H^1}^{q_s-2}\int_{\mathbb R^d}\frac{|u|^2}{|x|^s}\,dx
 \lesssim_d\|u\|_{\mathcal H^1}^{q_s}.
\]
For $q_s<q<\infty$, we combine \eqref{orig:2.2} and \eqref{orig:2.3} to obtain
\begin{align*}
 \|u\|_{L^q(|x|>R)}
 &\le \|u\|_{L^\infty(|x|>R)}^{1-q_s/q}\|u\|_{L^{q_s}(|x|>R)}^{q_s/q}\\
 &\lesssim_d R^{-\frac{2d-2-s}{4}(1-q_s/q)}\|u\|_{\mathcal H^1}.
\end{align*}
The cases $q=q_s$ and $q=\infty$ follow from \eqref{orig:2.3} and \eqref{orig:2.2}, respectively.
\end{proof}

We recall the generalized Strichartz estimates for the free wave equation (see Ginibre and Velo~\cite{r12} and Li, Luo and Shen~\cite[Proposition~7.1]{r23}). Write $D_x=\sqrt{-\Delta}$.

\begin{proposition}[Strichartz estimates for the free wave equation]\label{orig:free-est}
Let $2\le p_1,p_2\le\infty$, $2\le q_1,q_2<\infty$ and $\rho_1,\rho_2,\gamma\in\mathbb R$ satisfy
\begin{equation}\label{orig:2.5}
 \frac{2}{p_i}+\frac{d-1}{q_i}\le\frac{d-1}{2},\qquad
 (p_i,q_i)\ne\left(2,\frac{2(d-1)}{d-3}\right)\ \text{if }d\ge4,\qquad i=1,2,
\end{equation}
and
\[
 \frac1{p_1}+\frac d{q_1}=\frac d2+\rho_1-\gamma,\qquad
 \frac1{p_2}+\frac d{q_2}=\frac{d-2}{2}+\rho_2+\gamma.
\]
Let $T>0$ and suppose that $u$ solves
\[
 \begin{cases}
 \partial_t^2u-\Delta u=f(x,t), &(x,t)\in\mathbb R^d\times[0,T],\\
 u|_{t=0}=u_0\in\dot H^\gamma,\\
 \partial_t u|_{t=0}=u_1\in\dot H^{\gamma-1}.
 \end{cases}
\]
Then
\[
\begin{aligned}
 &\|(u(\cdot,T),\partial_t u(\cdot,T))\|_{\dot H^\gamma\times\dot H^{\gamma-1}}
   +\|D_x^{\rho_1}u\|_{L^{p_1}([0,T];L^{q_1})}\\
 &\qquad\le C\left(\|(u_0,u_1)\|_{\dot H^\gamma\times\dot H^{\gamma-1}}
   +\|D_x^{-\rho_2}f\|_{L^{\bar p_2}([0,T];L^{\bar q_2})}\right).
\end{aligned}
\]
Here $1/p_2+1/\bar p_2=1$ and $1/q_2+1/\bar q_2=1$. The constant $C$ is independent of $T$ and $u$.
\end{proposition}
We call $(p,q)$ a free wave admissible pair if $2\le p\le\infty$, $2\le q<\infty$ and \eqref{orig:2.5} holds for $(p,q)$.
In what follows we take $\gamma=1$, $\rho_1=\rho_2=0$, $(p_1,q_1)=(p,q)$ and $(p_2,q_2)=(\infty,2)$. In this case $1/p+d/q=(d-2)/2$ and the estimate holds with $\|(u,\partial_t u)\|_{C([0,T];\dot H^1\times L^2)}$ in place of the norm at time $T$ (see Keel and Tao~\cite[Corollary~1.3]{kt}).
\begin{remark}\label{orig:free-radial}
For $d=3$, Fang and Wang~\cite{r10} and Klainerman and Machedon~\cite{r22} proved the $L^2_tL^\infty_x$ estimate at energy regularity for the radial case.
\end{remark}
\paragraph{Local estimate for the potential term.} Let $I=[0,T]$ with $0<T\le1$ and $V(x)=|x|^{-s}$. Consider
\[
 \partial_t^2 v-\Delta v+Vv=f(x,t),\qquad
 (v,\partial_t v)(0)=(v_0,v_1)\in\mathcal H^1\times L^2,
\]
where $f\in L^1(I;L^2)$. To apply Proposition~\ref{orig:free-est} with $f-Vv$ on the right-hand side, we need $Vv\in L^1(I;L^2)$. Since $s<3/2$, we choose $p>2$ sufficiently close to $2$ that $s<1+1/p$. Let
\[
 \frac1p+\frac d q=\frac{d-2}{2},\qquad \frac1m+\frac1q=\frac12 .
\]
Then $(p,q)$ satisfies \eqref{orig:2.5}, and $d/m=1+1/p>s$.
Let $X_T$ be the Banach space of functions $v\in C(I;\dot H^1)\cap L^p(I;L^q)$ with $\partial_t v\in C(I;L^2)$, equipped with the norm
\[
 \|v\|_{X_T}=\|v\|_{C(I;\dot H^1)}
       +\|\partial_t v\|_{C(I;L^2)}+\|v\|_{L^p(I;L^q)}.
\]
Since $v\mapsto(v,\partial_t v)(0)$ is continuous, the functions $v\in X_T$ with $(v,\partial_t v)(0)=(v_0,v_1)$ form a closed, hence complete, subset of $X_T$. By Proposition~\ref{orig:free-est} this subset contains the free wave with initial data $(v_0,v_1)$. For each such $v$,
\[
 v(t)-v_0=\int_0^t(\partial_t v)(\tau)\,d\tau \quad\text{in }L^2,\qquad t\in I.
\]
Let $B_1=B(0,1)$. By H\"older's inequality,
\[
 \int_0^T\|Vv(t)\|_{L^2(B_1)}\,dt
 \le \|V\|_{L^m(B_1)}\int_0^T\|v(t)\|_{L^q(B_1)}\,dt
 \lesssim_{d,s,p}T^{1-1/p}\|v\|_{L^p(I;L^q)}.
\]
Since $V^2\le V\le1$ on $B_1^c$,
\[
\begin{aligned}
 \int_0^T\|Vv(t)\|_{L^2(B_1^c)}\,d t
 &\le T\|V^{1/2}v_0\|_2+\int_0^T\!\int_0^t\|(\partial_t v)(\tau)\|_2\,d\tau\,d t\\
 &\le T\|V^{1/2}v_0\|_2+T^2\|\partial_t v\|_{L^\infty(I;L^2)} .
\end{aligned}
\]

Let $\mathcal T_V(v)$ solve
\[
 (\partial_t^2-\Delta)\mathcal T_V(v)=f-|x|^{-s}v,\qquad
 (\mathcal T_V(v),\partial_t\mathcal T_V(v))|_{t=0}=(v_0,v_1).
\]
The estimates for $Vv$ on $B_1$ and $B_1^c$ give $f-|x|^{-s}v\in L^1(I;L^2)$. Hence $\mathcal T_V(v)\in X_T$ by Proposition~\ref{orig:free-est}.
For $v,\widetilde v\in X_T$ with the prescribed initial data, $\mathcal T_V(v)-\mathcal T_V(\widetilde v)$ solves the wave equation with initial data $(0,0)$ and forcing $-V(v-\widetilde v)$. Applying Proposition~\ref{orig:free-est} and using $(v-\widetilde v)(0)=0$ in the estimate on $B_1^c$, we obtain
\[
 \|\mathcal T_V(v)-\mathcal T_V(\widetilde v)\|_{X_T}
 \lesssim\|V(v-\widetilde v)\|_{L^1(I;L^2)}
 \lesssim_{d,s,p}(T^{1-1/p}+T^2)\|v-\widetilde v\|_{X_T}.
\]
For $T$ sufficiently small, $\mathcal T_V$ is a contraction with Lipschitz constant at most $1/2$ on $\{v\in X_T:(v,\partial_t v)(0)=(v_0,v_1)\}$. For the fixed point $v$ and $0\le t'\le t\le T$, Hardy's inequality gives
\[
\begin{aligned}
 \|V^{1/2}(v(t)-v(t'))\|_2
 &\le\|(v(t)-v(t'))/|x|\|_{L^2(B_1)}+\|v(t)-v(t')\|_{L^2(B_1^c)}\\
 &\lesssim_d\|\nabla(v(t)-v(t'))\|_2+\int_{t'}^t\|\partial_t v(\tau)\|_2\,d\tau .
\end{aligned}
\]
Thus $(v,\partial_t v)\in C(I;\mathcal H^1\times L^2)$ and $\partial_t^2 v+H_s v=f$ in distributions. For the prescribed initial data $(v_0,v_1)$, there is at most one distributional solution with this regularity. Hence $v$ agrees with the Duhamel solution for $H_s$. By time translation and subdivision, $Vv\in L^1_{\rm loc}L^2$ throughout the lifespan of $v$ if $f\in L^1_{\rm loc}L^2$.

Suppose that $(v_0,v_1)=(0,0)$ on $B(x_0,R)$ and $f=0$ in the cone $|x-x_0|<R-t$. By finite speed of propagation for the free wave equation, the free wave with data $(v_0,v_1)$ and all subsequent iterates of $\mathcal T_V$ vanish in this cone. Passing to the limit and iterating on successive short intervals, we obtain $v=0$ for $|x-x_0|<R-t$. If $(v_0,v_1)=(0,0)$ for $|x-x_0|>R$ and $f=0$ for $|x-x_0|>R+t$, the same argument gives $v=0$ in this exterior region.

\section{Inward/Outward Energy}\label{orig:sec3}
Throughout this section $u$ is as in Theorem~\ref{orig:thm-energy}. For both the linear and the defocusing equations we split the total energy into two parts, $E_-(t)$ and $E_+(t)$. Roughly speaking, the inward energy moves toward the origin and the outward energy moves away from it. We shall use the flux through light cones to estimate the energy in $|x|<c|t|$ as $t\to\pm\infty$, where $0<c<1$.

\subsection{Energy flux formula}
Away from the origin, inward energy is converted into outward energy at the rate $M(x,t)$ per unit volume. For $d=3$ there is an additional contribution at $x=0$.

Let $\Omega\subset\mathbb R^d\times\mathbb R$ be a radially symmetric region of the form
\[
 \Omega=\{(r\omega,t)\in\mathbb R^d\times\mathbb R:(r,t)\in\mathcal P,\ \omega\in\mathbb S^{d-1}\}.
\]
Here $\mathcal P\subset[0,\infty)\times\mathbb R$ is a bounded closed region whose boundary is a simple polygonal curve with sides parallel to the $t$-axis, the $r$-axis or the lines $t\pm r=0$. The faces of $\partial\Omega$ away from $r=0$ lie in time slices, cylinders or light cones. We write $d\mathbf{S}$ for the outward unit normal times the surface measure $dS$. For energy solutions the fluxes across cylinders and cones are defined for almost every radius and almost every cone parameter, respectively. The integrals of $e_\pm$ over time slices are defined for every $t$ since $e_\pm\in C(\mathbb R;L^1)$.

\begin{proposition}[Inward/outward energy flux]\label{orig:flux}
Let $d\ge3$. Define two vector fields in $\mathbb R^d\times\mathbb R$ by
\begin{align*}
 \mathbf{V}_-&=\left[-\frac14|\mathbf{L}_+u|^2+\frac12e'(x,t)\right]\frac{\vec x}{|x|}
              +\left[\frac14|\mathbf{L}_+u|^2+\frac12e'(x,t)\right]\vec e,\\
 \mathbf{V}_+&=\left[\frac14|\mathbf{L}_-u|^2-\frac12e'(x,t)\right]\frac{\vec x}{|x|}
              +\left[\frac14|\mathbf{L}_-u|^2+\frac12e'(x,t)\right]\vec e,
\end{align*}
where $\vec x=(x,0)$ and $\vec e=(0,\ldots,0,1)$. Then
\[
 \int_{\partial\Omega}\mathbf{V}_\pm\cdot d\mathbf{S}
 =\pm\iint_\Omega M(x,t)\,dx\,dt.
\]
For each segment $\{0\}\times[t_1,t_2]$ of $\partial\mathcal P$ on the $t$-axis, we include in the left-hand side the limiting flux through the inner cylinder $|x|=\rho$ as $\rho\downarrow0$ along the sequence in Appendix~A. This flux is
\[
 \mp\pi\int_{t_1}^{t_2}|u(0,t)|^2\,dt\quad(d=3),\qquad 0\quad(d\ge4),
\]
with the plus sign for $\mathbf{V}_-$ and the minus sign for $\mathbf{V}_+$. For $d=3$, $x\mapsto u(x,\cdot)$ is continuous into $L^2(I)$ for each compact time interval $I$ by Appendix~A.
\end{proposition}

We use the following two identities to prove Proposition~\ref{orig:flux}.
\begin{lemma}\label{orig:div}
For a smooth real-valued function $u$, let
\[
 \operatorname{Eq}(u)=\partial_t^2u-\Delta u+\frac{u}{|x|^s}+\eta|u|^{\kappa-1}u.
\]
Then for $r=|x|>0$ we have
\begin{align*}
 \partial_t\left[\frac12|\mathbf{L}_-u|^2+e'\right]
 +\nabla\cdot\left[\not\!\nabla u\,\mathbf{L}_-u+\frac{x}{r}\left(\frac12|\mathbf{L}_-u|^2-e'\right)\right]
 &=-\operatorname{Eq}(u)\mathbf{L}_-u+2M,\\
 \partial_t\left[\frac12|\mathbf{L}_+u|^2+e'\right]
 +\nabla\cdot\left[-\not\!\nabla u\,\mathbf{L}_+u+\frac{x}{r}\left(-\frac12|\mathbf{L}_+u|^2+e'\right)\right]
 &=\operatorname{Eq}(u)\mathbf{L}_+u-2M.
\end{align*}
\end{lemma}
\begin{proof}
Taking the sum and the difference, we see that it suffices to prove
\begin{align}
 &\partial_t\left[2e+\frac{(d-1)(d-2)}{2r^2}|u|^2
                  +\frac{d-1}{r^2}u(x\cdot\nabla u)\right]\notag\\
 &\qquad+\nabla\cdot\left[-2(\partial_t u)\not\!\nabla u-2\frac{x}{r}(\partial_t u)\mathbf{L}u\right]
 =2(\partial_t u)\operatorname{Eq}(u),\label{orig:divsum}\\
 &\partial_t[-2(\partial_t u)\mathbf{L}u]
 +\nabla\cdot\left[2\not\!\nabla u\,\mathbf{L}u+\frac{x}{r}
       \left(|\mathbf{L}u|^2+|\partial_t u|^2-2e'\right)\right]\notag\\
 &\qquad=-2\operatorname{Eq}(u)\mathbf{L}u+4M(x,t).\label{orig:divdiff}
\end{align}
Since
\[
 -2(\partial_t u)\not\!\nabla u-2\frac{x}{r}(\partial_t u)\mathbf{L}u
 =-2(\partial_t u)\nabla u-\frac{(d-1)x}{r^2}u\,\partial_t u,
\]
\eqref{orig:divsum} follows from the energy identity
\[
 \partial_t e-\nabla\cdot[(\partial_t u)\nabla u]=(\partial_t u)\operatorname{Eq}(u)
\]
and the identity
\[
 \partial_t\left[\frac{(d-1)(d-2)}{2r^2}|u|^2+\frac{d-1}{r^2}u(x\cdot\nabla u)\right]
 =\nabla\cdot\left[\frac{(d-1)x}{r^2}u\,\partial_t u\right].
\]

We split the left-hand side of \eqref{orig:divdiff} into $I_1+I_2+I_3$, where
\begin{align*}
 I_1&=\partial_t[-2(\partial_t u)\mathbf{L}u]+\nabla\cdot\left[\frac{x}{r}|\partial_t u|^2\right],\\
 I_2&=\nabla\cdot\left[2\not\!\nabla u\,\mathbf{L}u
      +\frac{x}{r}\left(|\mathbf{L}u|^2-|\not\!\nabla u|^2-\frac{(d-3)(d-1)}{4r^2}|u|^2\right)\right],\\
 I_3&=\nabla\cdot\left[\frac{x}{r}\left(-\frac{|u|^2}{r^s}
                         -\frac{2\eta}{\kappa+1}|u|^{\kappa+1}\right)\right].
\end{align*}
First,
\begin{align*}
 I_1&=-2(\partial_t^2u)\mathbf{L}u-2(\partial_t u)\partial_r\partial_t u
        -\frac{d-1}{r}|\partial_t u|^2
        +\partial_r|\partial_t u|^2+\frac{d-1}{r}|\partial_t u|^2\\
    &=-2(\partial_t^2u)\mathbf{L}u.
\end{align*}
Substituting $\not\!\nabla u=\nabla u-(x/r)\partial_r u$ and
$\mathbf{L}u=\partial_r u+(d-1)u/(2r)$ into $I_2$, we obtain
\begin{align*}
 I_2
 &=\nabla\cdot\left[2\nabla u\,\mathbf{L}u+\frac{x}{r}\left(
    (\mathbf{L}u-2\partial_r u)\mathbf{L}u-|\not\!\nabla u|^2
           -\frac{(d-3)(d-1)}{4r^2}|u|^2\right)\right]\\
 &=2(\Delta u)\mathbf{L}u+2\nabla u\cdot\nabla(\mathbf{L}u)
   +\nabla\cdot\left[\frac{x}{r}\left(\frac{d-1}{2r^2}|u|^2-|\nabla u|^2\right)\right].
\end{align*}
Here
\begin{align*}
 2\nabla u\cdot\nabla(\mathbf{L}u)
 &=2\sum_j\partial_j u\,\partial_j\left(\sum_k\frac{x_k}{r}\partial_k u+\frac{d-1}{2r}u\right)\\
 &=2\sum_{j,k}\left(\frac{\delta_{jk}}r-\frac{x_jx_k}{r^3}\right)\partial_j u\,\partial_k u
    +2\sum_{j,k}\frac{x_k}{r}\partial_j u\,\partial_j\partial_k u\\
 &\quad+\frac{d-1}{r}|\nabla u|^2-\frac{d-1}{r^3}u(x\cdot\nabla u),\\
 \nabla\cdot\left[\frac{x}{r}\left(\frac{d-1}{2r^2}|u|^2-|\nabla u|^2\right)\right]
 &=\frac{(d-3)(d-1)}{2r^3}|u|^2+\frac{d-1}{r^3}u(x\cdot\nabla u)\\
 &\quad-\frac{d-1}{r}|\nabla u|^2-2\sum_{j,k}\frac{x_k}{r}\partial_j u\,\partial_k\partial_j u.
\end{align*}
Thus
\begin{align*}
 I_2 &=2(\Delta u)\mathbf{L}u+\frac{2}{r}\left(|\nabla u|^2-|\partial_r u|^2\right)
                         +\frac{(d-3)(d-1)}{2r^3}|u|^2\\
     &=2(\Delta u)\mathbf{L}u+\frac{2}{r}|\not\!\nabla u|^2+\frac{(d-3)(d-1)}{2r^3}|u|^2.
\end{align*}
Finally,
\begin{align*}
 I_3&=-\frac{d-1-s}{r^{s+1}}|u|^2-\frac{2u}{r^s}\partial_r u
     -\frac{2\eta(d-1)}{(\kappa+1)r}|u|^{\kappa+1}
     -2\eta|u|^{\kappa-1}u\,\partial_r u\\
    &=-2\left(\frac{u}{r^s}+\eta|u|^{\kappa-1}u\right)
         \left(\partial_r u+\frac{d-1}{2r}u\right)
     +\frac{s|u|^2}{r^{s+1}}+\frac{\eta(d-1)(\kappa-1)}{(\kappa+1)r}|u|^{\kappa+1}.
\end{align*}
Collecting the three terms, we have
\begin{align*}
 I_1+I_2+I_3
 &=-2\left(\partial_t^2u-\Delta u+\frac{u}{r^s}+\eta|u|^{\kappa-1}u\right)\mathbf{L}u\\
 &\quad+\frac{2|\not\!\nabla u|^2}{r}+\frac{(d-3)(d-1)}{2r^3}|u|^2
        +\frac{s|u|^2}{r^{s+1}}+\frac{\eta(d-1)(\kappa-1)}{(\kappa+1)r}|u|^{\kappa+1}\\
 &=-2\operatorname{Eq}(u)\mathbf{L}u+4M(x,t).\qedhere
\end{align*}
\end{proof}

\begin{remark}\label{orig:moridentity}
We explain how the Morawetz identity gives the integrability of $M$. Fix $t_1<t_2$. By Proposition~\ref{orig:fixed-morawetz}, for every $R>0$ we have
\[
\begin{aligned}
 2\int_{t_1}^{t_2}\!\int_{r>R}M\,dx\,dt
 &\le 2E+\frac{\max\{1-s,0\}}{2R}\int_{t_1}^{t_2}\!\int_{r<R}r^{-s}|u|^2\,dx\,dt\\
 &\quad+\frac{\eta\max\{2-(d-1)(\kappa-1),0\}}{2R(\kappa+1)}
       \int_{t_1}^{t_2}\!\int_{r<R}|u|^{\kappa+1}\,dx\,dt .
\end{aligned}
\]
We omit the integral of $|u|^{\kappa+1}$ when $\eta=0$. When $s<1$, Hardy's inequality gives
\[
 \frac1R\int_{t_1}^{t_2}\!\int_{r<R}r^{-s}|u|^2\,dx\,dt
 \le R^{1-s}\int_{t_1}^{t_2}\!\int_{\mathbb R^d}\frac{|u|^2}{r^2}\,dx\,dt
 \lesssim (t_2-t_1)E R^{1-s}.
\]
If $\eta=1$ and $(d-1)(\kappa-1)<2$, then $\kappa+1<2d/(d-2)$. By H\"older's and Sobolev's inequalities,
\[
\begin{aligned}
 \frac1R\int_{t_1}^{t_2}\!\int_{r<R}|u|^{\kappa+1}\,dx\,dt
 &\lesssim R^{d-1-(d-2)(\kappa+1)/2}\int_{t_1}^{t_2}\|\nabla u(t)\|_2^{\kappa+1}\,dt\\
 &\lesssim (t_2-t_1) E^{(\kappa+1)/2} R^{d-1-(d-2)(\kappa+1)/2}.
\end{aligned}
\]
The exponent of $R$ is positive since $\kappa<1+2/(d-1)$. Letting $R\downarrow0$ with $t_1,t_2$ fixed and then $t_1\to-\infty$ and $t_2\to+\infty$, we obtain $\int_{-\infty}^{+\infty}\!\int_{\mathbb R^d}M(x,t)\,dx\,dt\le E$ by monotone convergence.
\end{remark}

\begin{proof}[Proof of Proposition~\ref{orig:flux}]
Suppose first that $\Omega$ does not meet the $t$-axis. Integrating the two identities of Lemma~\ref{orig:div} over $\Omega$ with $\operatorname{Eq}(u)=0$, we obtain
\[
 2\int_{\partial\Omega}\mathbf{V}_\pm\cdot d\mathbf{S}
 \ \pm\int_{\partial\Omega}(\not\!\nabla u\,\mathbf{L}_\mp u,0)\cdot d\mathbf{S}
 =\pm 2\iint_\Omega M(x,t)\,dx\,dt.
\]
On each face of $\partial\Omega$ the normal is a linear combination of $\vec x$ and $\vec e$. Thus the second integral vanishes since
\[
 \frac{x}{r}\cdot\not\!\nabla u
 =\frac{x}{r}\cdot\left(\nabla u-\frac{x}{r}\partial_r u\right)=0.
\]
See also Miao and Shen~\cite[Section~7.2.3]{r27}.
For energy solutions, the same flux formula follows by a standard smooth approximation argument.

Now suppose $\partial\mathcal P$ contains a segment $\{0\}\times[t_1,t_2]$. We apply the formula to $\Omega\cap\{r\ge\rho\}$. For $\rho>0$ sufficiently small the corresponding part of the inner cylinder is
\[
 \Sigma_\rho=\{(x,t):|x|=\rho,\ t_1+\sigma_1\rho\le t\le t_2+\sigma_2\rho\},
 \qquad \sigma_1,\sigma_2\in\{-1,0,1\}.
\]
Since $d\mathbf{S}=-(\vec x/\rho)\,d\sigma\,dt$ on $\Sigma_\rho$, we have
\[
 \int_{\Sigma_\rho}\mathbf{V}_\pm\cdot d\mathbf{S}
 =\mp\int_{t_1+\sigma_1\rho}^{t_2+\sigma_2\rho}\!\int_{|x|=\rho}
       \left(\frac14|\mathbf{L}_\mp u|^2-\frac12e'\right)d\sigma\,dt.
\]
Applying Appendix~A on a compact interval $I=[T_1,T_2]$ whose interior contains the time projection of $\Omega$, we may choose $\rho_j\downarrow0$ such that the flux formula holds on $\Omega\cap\{r\ge\rho_j\}$ and the flux through $\Sigma_{\rho_j}$ tends to the value stated in the proposition. An isolated point on the $t$-axis corresponds to $t_1=t_2$ and contributes zero. Letting $j\to\infty$ and using $M\in L^1$ by Remark~\ref{orig:moridentity} proves the formula.
\end{proof}

We now consider the fluxes of inward and outward energy through backward and forward light cones. For $\tau,z\in\mathbb R$, let
\[
 C^-(\tau)=\{(x,t):|x|+t=\tau\},\qquad C^+(z)=\{(x,t):t-|x|=z\}.
\]
For $t_1<t_2$, let $C^\pm$ denote the truncated cones and $K^\pm$ the regions inside them.
\begin{align*}
 C^-(\tau;t_1,t_2)&=\{(x,t)\in C^-(\tau):t_1\le t\le t_2\},\\
 C^+(z;t_1,t_2)&=\{(x,t)\in C^+(z):t_1\le t\le t_2\},\\
 K^-(\tau;t_1,t_2)&=\{(x,t):|x|+t<\tau,\ t_1\le t\le t_2\},\\
 K^+(z;t_1,t_2)&=\{(x,t):t-|x|>z,\ t_1\le t\le t_2\}.
\end{align*}
The outward unit normals on $C^-(\tau;t_1,t_2)$ and $C^+(z;t_1,t_2)$ are
\[
 \frac1{\sqrt2}\left(\frac{\vec x}{|x|}+\vec e\right)
 \quad\text{and}\quad
 \frac1{\sqrt2}\left(\frac{\vec x}{|x|}-\vec e\right),
\]
respectively. The energy fluxes through these cones are
\begin{align*}
 Q^-_-(\tau;t_1,t_2)
 &=\int_{C^-(\tau;t_1,t_2)}\mathbf{V}_-\cdot d\mathbf{S}
   =\frac1{\sqrt2}\int_{C^-(\tau;t_1,t_2)}e'(x,t)\,dS,
   &&t_1<t_2\le\tau,\\
 Q^-_+(\tau;t_1,t_2)
 &=\int_{C^-(\tau;t_1,t_2)}\mathbf{V}_+\cdot d\mathbf{S}
   =\frac1{2\sqrt2}\int_{C^-(\tau;t_1,t_2)}|\mathbf{L}_-u|^2\,dS,
   &&t_1<t_2\le\tau,\\
 Q^+_-(z;t_1,t_2)
 &=-\int_{C^+(z;t_1,t_2)}\mathbf{V}_-\cdot d\mathbf{S}
   =\frac1{2\sqrt2}\int_{C^+(z;t_1,t_2)}|\mathbf{L}_+u|^2\,dS,
   &&z\le t_1<t_2,\\
 Q^+_+(z;t_1,t_2)
 &=-\int_{C^+(z;t_1,t_2)}\mathbf{V}_+\cdot d\mathbf{S}
   =\frac1{\sqrt2}\int_{C^+(z;t_1,t_2)}e'(x,t)\,dS,
   &&z\le t_1<t_2.
\end{align*}
The superscript indicates whether the light cone is backward $(-)$ or forward $(+)$. The subscript indicates whether the energy is inward $(-)$ or outward $(+)$. The fluxes $Q^-_-$ and $Q^-_+$ measure energy leaving the shrinking ball $|x|<\tau-t$, while $Q^+_-$ and $Q^+_+$ measure energy entering the expanding ball $|x|<t-z$.

\begin{corollary}[The cone law]\label{orig:conelaw}
For each $t_0$, almost every $\tau>t_0$ and almost every $z<t_0$, we have
\begin{align*}
 E_-(0,\tau-t_0;t_0)&=\iint_{K^-(\tau;t_0,\tau)}M(x,t)\,dx\,dt+Q^-_-(\tau;t_0,\tau)
                      +\pi\int_{t_0}^\tau|u(0,t)|^2\,dt, &&d=3,\\
 E_-(0,\tau-t_0;t_0)&=\iint_{K^-(\tau;t_0,\tau)}M(x,t)\,dx\,dt+Q^-_-(\tau;t_0,\tau), &&d\ge4,\\
 E_+(0,t_0-z;t_0)&=\iint_{K^+(z;z,t_0)}M(x,t)\,dx\,dt+Q^+_+(z;z,t_0)
                   +\pi\int_z^{t_0}|u(0,t)|^2\,dt, &&d=3,\\
 E_+(0,t_0-z;t_0)&=\iint_{K^+(z;z,t_0)}M(x,t)\,dx\,dt+Q^+_+(z;z,t_0), &&d\ge4.
\end{align*}
\end{corollary}
\begin{proof}
Let $0<\varepsilon<\min\{\tau-t_0,t_0-z\}$. We apply Proposition~\ref{orig:flux} to $\mathbf{V}_-$ on $K^-(\tau;t_0,\tau-\varepsilon)$ and to $\mathbf{V}_+$ on $K^+(z;z+\varepsilon,t_0)$. For $d=3$ this gives
\begin{align*}
 &-E_-(0,\tau-t_0;t_0)+E_-(0,\varepsilon;\tau-\varepsilon)
     +Q^-_-(\tau;t_0,\tau-\varepsilon)+\pi\int_{t_0}^{\tau-\varepsilon}|u(0,t)|^2\,dt\\
 &\qquad=-\iint_{K^-(\tau;t_0,\tau-\varepsilon)}M(x,t)\,dx\,dt,\\
 &E_+(0,t_0-z;t_0)-E_+(0,\varepsilon;z+\varepsilon)
     -Q^+_+(z;z+\varepsilon,t_0)-\pi\int_{z+\varepsilon}^{t_0}|u(0,t)|^2\,dt\\
 &\qquad=\iint_{K^+(z;z+\varepsilon,t_0)}M(x,t)\,dx\,dt.
\end{align*}
For $d\ge4$ the integrals of $|u(0,t)|^2$ are absent. Since $e_\pm\in C(\mathbb R;L^1)$,
\begin{align*}
 E_-(0,\varepsilon;\tau-\varepsilon)
 &\le\|e_-(\tau-\varepsilon)-e_-(\tau)\|_1+\int_{|x|<\varepsilon}e_-(x,\tau)\,dx\longrightarrow0,\\
 E_+(0,\varepsilon;z+\varepsilon)
 &\le\|e_+(z+\varepsilon)-e_+(z)\|_1+\int_{|x|<\varepsilon}e_+(x,z)\,dx\longrightarrow0.
\end{align*}
Letting $\varepsilon\downarrow0$ gives the two identities.
\end{proof}

\subsection{Theory of inward/outward energy}
Letting the backward cones exhaust space-time, we recover the Morawetz estimate of Remark~\ref{orig:moridentity} with an additional term at the origin when $d=3$. In what follows we omit the integrals of $|u(0,t)|^2$ when $d\ge4$.

\begin{lemma}[Morawetz estimates]\label{orig:morawetz}
We have
\begin{align*}
 \iint_{\mathbb R^{1+d}}M(x,t)\,dx\,dt+\pi\int_{-\infty}^{+\infty}|u(0,t)|^2\,dt&\le E, &&d=3,\\
 \iint_{\mathbb R^{1+d}}M(x,t)\,dx\,dt&\le E, &&d\ge4.
\end{align*}
\end{lemma}
\begin{proof}
For each positive integer $n$ choose $\tau_n\in(n,n+1)$ such that the backward cone law holds at $t_0=-n$. Since $Q^-_-(\tau_n;-n,\tau_n)\ge0$,
\[
 \iint_{K^-(\tau_n;-n,\tau_n)}M(x,t)\,dx\,dt+\pi\int_{-n}^{\tau_n}|u(0,t)|^2\,dt
 \le E_-(0,\tau_n+n;-n)\le E.
\]
Letting $n\to\infty$ gives the estimates by monotone convergence.
\end{proof}
To estimate the inward energy in a ball, we average the cone law over the radius of its base. To bound the integral of $Q^-_-$, we observe that for almost every $(x,t)\in\mathbb R^d\times\mathbb R$,
\begin{equation}\label{orig:mu}
 M(x,t)\ge\mu\frac{e'(x,t)}{|x|},\qquad
 \mu=\begin{cases}s/2,&\eta=0,\\ \min\{s/2,(d-1)(\kappa-1)/4\},&\eta=1.\end{cases}
\end{equation}
\begin{lemma}\label{orig:coneshell}
For all $t_0\in\mathbb R$ and $0\le r_1<r_2$,
\[
 \int_{t_0+r_1}^{t_0+r_2}Q^-_-(\tau;t_0,\tau)\,d\tau
 \le\frac{r_2}{\mu}\iint_{\Omega^-(t_0;r_1,r_2)}M(x,t)\,dx\,dt,
\]
where $\Omega^-(t_0;r_1,r_2)=\{t_0+r_1\le |x|+t\le t_0+r_2,\ t\ge t_0\}$.
\end{lemma}
\begin{proof}
On $C^-(\tau)$ we have $t=\tau-|x|$ and $dS=\sqrt{2}\,dx$. Since $|x|\le r_2$ on $\Omega^-(t_0;r_1,r_2)$, Fubini's theorem and \eqref{orig:mu} give
\[
 \int_{t_0+r_1}^{t_0+r_2}Q^-_-(\tau;t_0,\tau)\,d\tau
 =\iint_{\Omega^-(t_0;r_1,r_2)}e'\,dx\,dt
 \le\frac{r_2}{\mu}\iint_{\Omega^-(t_0;r_1,r_2)}M\,dx\,dt.
\]
\end{proof}
\begin{corollary}\label{orig:localdir}
Let $\lambda>1$. The following inequalities hold for all $r>0$ and $t_0\in\mathbb R$:
\begin{align*}
 E_-(0,r;t_0)&\le C(\lambda,\mu)\iint_{K^-(t_0+\lambda r;t_0,t_0+\lambda r)}M\,dx\,dt
                                       +\pi\int_{t_0}^{t_0+\lambda r}|u(0,t)|^2\,dt,\\
 E_+(0,r;t_0)&\le C(\lambda,\mu)\iint_{K^+(t_0-\lambda r;t_0-\lambda r,t_0)}M\,dx\,dt
                                       +\pi\int_{t_0-\lambda r}^{t_0}|u(0,t)|^2\,dt,
\end{align*}
where $C(\lambda,\mu)=1+\lambda/[\mu(\lambda-1)]$.
\end{corollary}
\begin{proof}
Averaging in $r'$ and applying the cone law for almost every $r'\in[r,\lambda r]$, we obtain
\[
\begin{aligned}
 E_-(0,r;t_0)
 &\le \frac1{(\lambda-1)r}\int_r^{\lambda r}E_-(0,r';t_0)\,dr'\\
 &\le \iint_{K^-(t_0+\lambda r;t_0,t_0+\lambda r)}M\,dx\,dt
       +\pi\int_{t_0}^{t_0+\lambda r}|u(0,t)|^2\,dt\\
 &\quad+\frac1{(\lambda-1)r}
       \int_{t_0+r}^{t_0+\lambda r}Q^-_-(\tau;t_0,\tau)\,d\tau .
\end{aligned}
\]
By Lemma~\ref{orig:coneshell},
\[
 \frac1{(\lambda-1)r}\int_{t_0+r}^{t_0+\lambda r}Q^-_-(\tau;t_0,\tau)\,d\tau
 \le \frac{\lambda}{\mu(\lambda-1)}
       \iint_{\Omega^-(t_0;r,\lambda r)}M\,dx\,dt .
\]
Since $\Omega^-(t_0;r,\lambda r)\subset\overline{K^-(t_0+\lambda r;t_0,t_0+\lambda r)}$, we obtain the bound for $E_-(0,r;t_0)$. Time reversal gives the bound for $E_+(0,r;t_0)$.
\end{proof}
Corollary~\ref{orig:localdir} gives both a discrete and a time-integrated bound for the local energy. We use both bounds for $p=2$ in Section~\ref{orig:p-two-section} and the integrated bound again in Section~\ref{orig:scattering-bounds}.
\begin{corollary}\label{orig:discrete}
For $R\ge T>0$ and $a\in\mathbb R$, we have
\[
 \sum_{k\in\mathbb Z}\int_{|x|\le R}e(x,kT+a)\,dx\lesssim_{d,s,\kappa}\frac{RE}{T},
 \qquad
 \int_{\mathbb R}\!\!\int_{|x|\le R}e(x,t)\,dx\,dt\lesssim_{d,s,\kappa}RE.
\]
When $\eta=0$ the constants are independent of $\kappa$.
\end{corollary}
\begin{proof}
Apply Corollary~\ref{orig:localdir} with $t_0=kT$, $r=R$ and $\lambda=2$. Using the estimate on balls from Section~1.2, we obtain
\[
\begin{aligned}
 \int_{|x|\le R} e(x,kT)\,dx
 &\le E_-(0,R;kT)+E_+(0,R;kT)\\
 &\lesssim_{\mu}\left(\int_{kT-2R}^{kT+2R}\!\int_{\mathbb R^d}M(x,t)\,dx\,dt
                      +\pi\int_{kT-2R}^{kT+2R}|u(0,t)|^2\,dt\right).
\end{aligned}
\]
Almost every $t$ belongs to at most $\lceil4R/T\rceil$ of the intervals $[kT-2R,kT+2R]$. Summing in $k$ and applying Lemma~\ref{orig:morawetz} gives the first estimate for $a=0$. By time translation the bound holds uniformly for $kT+a$ in place of $kT$. Thus
\[
 \int_{\mathbb R}\!\!\int_{|x|\le R}e(x,t)\,dx\,dt
 =\int_0^T\sum_{k\in\mathbb Z}\int_{|x|\le R}e(x,kT+a)\,dx\,da
 \lesssim\int_0^T\frac{RE}{T}\,da=RE .
\]
\end{proof}
We now keep $t_0$ fixed and let $\tau\to+\infty$ in the backward cone law to recover the total inward energy at time $t_0$.
\begin{lemma}\label{orig:inftyflux}
For every $t_0\in\mathbb R$,
\begin{align*}
 E_-(t_0)&=\int_{t_0}^{\infty}\!\int_{\mathbb R^d}M(x,t)\,dx\,dt+\pi\int_{t_0}^\infty|u(0,t)|^2\,dt,&& d=3,\\
 E_-(t_0)&=\int_{t_0}^{\infty}\!\int_{\mathbb R^d}M(x,t)\,dx\,dt,&& d\ge4.
\end{align*}
\end{lemma}
\begin{proof}
By Corollary~\ref{orig:conelaw}, for almost every $\tau>t_0$,
\begin{equation}\label{orig:coneinf}
 E_-(0,\tau-t_0;t_0)=\iint_{K^-(\tau;t_0,\tau)} M(x,t)\,dx\,dt+Q^-_-(\tau;t_0,\tau)+\pi\int_{t_0}^\tau|u(0,t)|^2\,dt.
\end{equation}
By \eqref{orig:coneinf}, monotone convergence and Lemma~\ref{orig:morawetz}, the following limit exists and is finite.
\[
 \operatorname*{ess\,lim}_{\tau\to\infty} Q^-_-(\tau;t_0,\tau)
 =E_-(t_0)-\int_{t_0}^{\infty}\!\!\int_{\mathbb R^d}M(x,t)\,dx\,dt-\pi\int_{t_0}^\infty|u(0,t)|^2\,dt.
\]
The averages of $Q^-_-(\tau;t_0,\tau)$ over $[t_0+r,t_0+2r]$ have the same limit. By Lemma~\ref{orig:coneshell},
\[
 0\le\frac1r\int_{t_0+r}^{t_0+2r}Q^-_-(\tau;t_0,\tau)\,d\tau
 \lesssim_\mu \iint_{\Omega^-(t_0;r,2r)} M(x,t)\,dx\,dt\longrightarrow0
 \qquad(r\to\infty),
\]
since $M$ is integrable and $|x|+t\ge t_0+r$ on $\Omega^-(t_0;r,2r)$. Hence
\begin{equation}\label{orig:fluxlim}
 \operatorname*{ess\,lim}_{\tau\to\infty}Q^-_-(\tau;t_0,\tau)=0.
\end{equation}
Taking the limit in \eqref{orig:coneinf} proves the identity.
\end{proof}

\begin{proof}[Proof of Theorem 1.1]
\emph{Parts (a) and (b).} By Lemma~\ref{orig:inftyflux} and time reversal,
\begin{align*}
 E_-(t)&=\int_t^{+\infty}\!\int_{\mathbb R^d}M(x,\tau)\,dx\,d\tau+\pi\int_t^{+\infty}|u(0,\tau)|^2\,d\tau,\\
 E_+(t)&=\int_{-\infty}^t\!\int_{\mathbb R^d}M(x,\tau)\,dx\,d\tau+\pi\int_{-\infty}^t|u(0,\tau)|^2\,d\tau.
\end{align*}
Thus $E_-$ is nonincreasing and $E_+$ is nondecreasing. By Lemma~\ref{orig:morawetz},
\[
 \lim_{t\to+\infty}E_-(t)=\lim_{t\to-\infty}E_+(t)=0.
\]
The other two limits follow from $E_-(t)+E_+(t)=E$.

\emph{Part (c).} By the definition of $e_\pm$ and parts (a) and (b),
\[
 \int_{\mathbb R^d}e'(x,t)\,dx\lesssim \min\{E_-(t),E_+(t)\}\longrightarrow0
 \qquad(t\to\pm\infty).
\]
For $\eta=1$, $|u|^{\kappa+1}/(\kappa+1)\le e'$ also gives $\|u(t)\|_{\kappa+1}\to0$ in both time directions.

\emph{Part (d).} It suffices by time reversal to consider $t\to-\infty$. Part (b) gives $E_+(0,-ct;t)\le E_+(t)\to0$. To estimate $E_-(0,-ct;t)$, take $r=-ct$. Apply Corollary~\ref{orig:localdir} with $\lambda=(c+1)/(2c)$. We obtain
\[
 E_-(0,-ct;t)\lesssim_{c,\mu}
       \int_{-\infty}^{(1-c)t/2}\int_{\mathbb R^d}M(x,t')\,dx\,dt'
          +\pi\int_{-\infty}^{(1-c)t/2}|u(0,t')|^2\,dt'\longrightarrow0
\]
by Lemma~\ref{orig:morawetz}, since $(1-c)t/2\to-\infty$. The bound $\int_{|x|<c|t|}e(x,t)\,dx\le E_-(0,c|t|;t)+E_+(0,c|t|;t)$ now gives (d).
\end{proof}

\section{Radial Strichartz estimates}\label{orig:sec-strichartz}
In this section we prove the radial Strichartz estimates of Theorem~\ref{orig:thm-linear}, which we shall use in Section~\ref{orig:sec5} to prove scattering for the defocusing equation.

\paragraph{Local Strichartz estimates.}
To obtain the global $L^2_tL^q_x$ bound on the unit ball in Section~\ref{orig:p-two-section}, we first consider a finite time interval.

Let $u$ be a radial solution of \eqref{orig:forced-linear} with $f=0$. Write $r=|x|$, $V=r^{-s}$ and $B_R=B(0,R)$. Let $(p,q)$ satisfy
\begin{equation}\label{orig:4.1}
 \frac2p+\frac{d-1}{q}\le\frac{d-1}{2},\qquad
 \frac1p+\frac dq=\frac{d-2}{2},\qquad 2\le p,q\le\infty .
\end{equation}
For $d=3$ the endpoint $(2,\infty)$ is available for radial data by Remark~\ref{orig:free-radial}. Applying the free wave estimate to $\partial_t^2 u-\Delta u=-|x|^{-s}u$ gives, for $T>0$,
\begin{equation}\label{orig:4.2}
\begin{aligned}
 \|u\|_{L^p([0,T];L^q)}
 &\lesssim_{d,p,q}\|(u_0,u_1)\|_{\dot H^1\times L^2}
                     +\left\|\frac{u}{|x|^s}\right\|_{L^1([0,T];L^2)}\\
 &\lesssim_{d,s,p,q}(1+T)\|(u_0,u_1)\|_{\mathcal H^1\times L^2}.
\end{aligned}
\end{equation}
Although the bound in \eqref{orig:4.2} grows with $T$, we shall need it only on unit time intervals. We now estimate $Vu$ to see where the restriction $s<3/2$ enters.

\begin{remark}\label{orig:4.1-rem}
For $s=1$ the Morawetz estimate in Lemma~\ref{orig:morawetz} controls the integral of $|Vu|^2=r^{-2}|u|^2$ over all space and time. For general $s$, $M$ contains $\tfrac{s}{4}r^{-1-s}|u|^2$. On $0<r<1$ we have $r^{-2s}\le r^{-1-s}$ only for $s\le1$. If $d\ge4$ we can also use $r^{-3}|u|^2$ for $s\le3/2$, but its coefficient vanishes for $d=3$.

Let $q_{D'}$ be the spatial exponent in \eqref{orig:4.1} for $p=2$, so that
\[
 \frac1{q_{D'}}=\frac{d-3}{2d},\qquad \frac12=\frac{3}{2d}+\frac1{q_{D'}}.
\]
The pair $(2,q_{D'})$ corresponds to $D'$ in Figure~\ref{orig:region}, with $q_{D'}=\infty$ for $d=3$.
Let $I=[0,\delta]$, $0<\delta\le1$. By Section~2, $Vu\in L^1(I;L^2)$.
The free wave estimate at $(2,q_{D'})$, H\"older's inequality on $B_1$ and $V^2\le V$ on $B_1^c$ give
\[
\begin{aligned}
 \|u\|_{L^2(I;L^{q_{D'}})}
 &\lesssim_d\|(u_0,u_1)\|_{\mathcal H^1\times L^2}+\|Vu\|_{L^1(I;L^2)}<\infty,\\
 \|Vu\|_{L^1(I;L^2)}
 &\le\delta^{1/2}\|V\|_{L^{2d/3}(B_1)}\|u\|_{L^2(I;L^{q_{D'}})}
       +\delta\|(u_0,u_1)\|_{\mathcal H^1\times L^2}.
\end{aligned}
\]
In polar coordinates,
\[
 \|V\|_{L^{2d/3}(B_1)}^{2d/3}
 \sim_d\int_0^1 r^{d-1-2ds/3}\,dr<\infty
 \quad\Longleftrightarrow\quad s<3/2 .
\]
At $s=3/2$ the integral diverges logarithmically. For $s<3/2$ we take $\delta=\delta(d,s)>0$ sufficiently small to absorb the term in $\|u\|_{L^2(I;L^{q_{D'}})}$. By time translation and conservation of energy,
\[
 \|Vu\|_{L^1([0,T];L^2)}
 \lesssim_{d,s}\lceil T/\delta\rceil\|(u_0,u_1)\|_{\mathcal H^1\times L^2}
 \lesssim_{d,s}(1+T)\|(u_0,u_1)\|_{\mathcal H^1\times L^2}.
\]
This proves \eqref{orig:4.2}.
\end{remark}

\subsection{Special Strichartz estimates}
For $r=|x|>0$ and $2<q<\infty$, \eqref{orig:2.2} gives
\[
 |u(x,t)|^q\lesssim_{d,q}\|u(t)\|_{\mathcal H^1}^{q-2}
 \frac{|u(x,t)|^2}{r^{(2d-2-s)(q-2)/4}} .
\]
To obtain the weights $r^{-s}$ in the potential energy and $r^{-1-s}$ in Lemma~\ref{orig:morawetz}, we take
\[
\begin{aligned}
 \frac{2d-2-s}{4}(q_s-2)&=s,   & q_s&=2+\frac{4s}{2d-2-s},\\
 \frac{2d-2-s}{4}(p_s-2)&=1+s, & p_s&=2+\frac{4(1+s)}{2d-2-s}.
\end{aligned}
\]
Put $2^*=2d/(d-2)$.

\begin{proposition}\label{orig:4.2-prop}
For $q_s\le q\le 2^*$ we have
\begin{equation}\label{orig:fixed-time}
 \|u(t)\|_q\lesssim_{d,s,q}\|u(t)\|_{\mathcal H^1},\qquad t\in\mathbb R,
\end{equation}
and
\[
 \|u\|_{L^\infty(\mathbb R;L^q)}+\|u\|_{L^{p_s}(\mathbb R;L^{p_s})}
\lesssim_{d,s,q}\|(u_0,u_1)\|_{\mathcal H^1\times L^2}.
\]
\end{proposition}
\begin{proof}
Write $1/q=(1-\theta)/q_s+\theta/2^*$ with $0\le\theta\le1$. By \eqref{orig:2.3} and the Sobolev inequality,
\[
 \|u(t)\|_q
 \le \|u(t)\|_{q_s}^{1-\theta}\|u(t)\|_{2^*}^{\theta}
 \lesssim_{d,s,q}\|u(t)\|_{\mathcal H^1}.
\]
At $t=0$, \eqref{orig:fixed-time} gives the embedding for every radial $u_0\in\mathcal H^1$. The $L^\infty_tL^q_x$ estimate follows by energy conservation. Taking $q=p_s$ in the pointwise estimate above and integrating in $x$ and $t$, we obtain
\[
\begin{aligned}
 \int_{\mathbb R}\!\int_{\mathbb R^d}|u(x,t)|^{p_s}\,dx\,dt
&\lesssim_{d,s}\int_{\mathbb R}\|u(t)\|_{\mathcal H^1}^{p_s-2}
       \int_{\mathbb R^d}\frac{|u(x,t)|^2}{|x|^{1+s}}\,dx\,dt\\
 &\lesssim_{d,s} E^{p_s/2}
 \sim_{d,s}\|(u_0,u_1)\|_{\mathcal H^1\times L^2}^{p_s}
\end{aligned}
\]
by energy conservation and Lemma~\ref{orig:morawetz}.
\end{proof}
In the $(1/p,1/q)$ plane, Proposition~\ref{orig:4.2-prop} gives the estimates on $AB$ and at $C$, where
\[
 A=\left(0,\frac{d-2}{2d}\right),\qquad B=\left(0,\frac1{q_s}\right),\qquad
 C=\left(\frac1{p_s},\frac1{p_s}\right).
\]
Interpolation gives the estimates on $BC$.

\subsection{Strichartz estimates for \texorpdfstring{$p=2$}{p = 2}}\label{orig:p-two-section}
For $R>0$ let
\[
 A_R=\{x\in\mathbb R^d:R<|x|<2R\},\qquad
 A_R^*=\{x\in\mathbb R^d:R/2<|x|<4R\}.
\]
For $s=1$ and $(1/2,1/\widetilde q)\in DD'$, the iteration in~\cite[Lemma~7.9]{r23} gives $\|u\|_{L^2([0,T];L^{\widetilde q})}\lesssim_{d,\widetilde q,\alpha} T^\alpha E^{1/2}$ for $T\ge1$ and every $\alpha>0$. Applying this bound on intervals of length $R=2^j\ge1$, Li, Luo and Shen~\cite[(7.13)--(7.17)]{r23} used finite speed of propagation and the discrete local energy estimate to obtain
\[
 \|u\|_{L^2(\mathbb R;L^{\widetilde q}(A_R))}\lesssim_{d,\widetilde q,\alpha} R^\alpha E^{1/2}.
\]
For $2\le p\le\infty$, interpolation with the estimate $\|u\|_{L^\infty(\mathbb R;L^{2^*}(A_R))}\lesssim_d R^{-(d-1)/(2d)}E^{1/2}$ at $A$ gives
\[
 \|u\|_{L^p(\mathbb R;L^q(A_R))}
 \lesssim_{d,p,\widetilde q,\alpha} R^{2\alpha/p-(1-2/p)(d-1)/(2d)} E^{1/2},
 \qquad \frac1q=\frac{1-2/p}{2^*}+\frac{2}{p\widetilde q}.
\]
For $p>2$ we can choose $\alpha$ small enough to make the exponent of $R$ negative. At $p=2$ the exponent is $\alpha$ for every $\widetilde q$.

To sum over the annuli at $p=2$, we localize the radial Sobolev estimate to $A_R^*$.

\begin{lemma}\label{orig:4.3-lem}
Let $u\in\dot H^1(\mathbb R^d)$ be radial. For $R>0$ and $2\le q\le\infty$ we have
\begin{equation}\label{orig:annular-interpolation}
\begin{aligned}
 \|u\|_{L^q(A_R)}
 &\lesssim_{d,q} R^{-(d-1)(\frac12-\frac1q)}
 \|u\|_{L^2(A_R^*)}^{\frac12+\frac1q}
 \left(\|\nabla u\|_{L^2(A_R^*)}+R^{-1}\|u\|_{L^2(A_R^*)}\right)^{\frac12-\frac1q}.
\end{aligned}
\end{equation}
\end{lemma}
\begin{proof}
Choose a smooth radial cutoff $\chi_R$ supported in $A_R^*$ with $\chi_R=1$ on $A_R$ and $|\nabla\chi_R|\lesssim R^{-1}$. Since $r\sim R$ on $A_R^*$, we have
\[
\begin{aligned}
 \|u\|_{L^\infty(A_R)}^2
 &\lesssim \int_{R/2}^{4R}|\chi_R u|\,|\partial_r(\chi_R u)|\,dr\\
 &\lesssim_d R^{-(d-1)}\int_{A_R^*}|\chi_R u|\,|\nabla(\chi_R u)|\,dx\\
 &\lesssim_d R^{-(d-1)}\|u\|_{L^2(A_R^*)}
       \left(\|\nabla u\|_{L^2(A_R^*)}+R^{-1}\|u\|_{L^2(A_R^*)}\right).
\end{aligned}
\]
For $2<q<\infty$ we use
\[
 \|u\|_{L^q(A_R)}\le \|u\|_{L^2(A_R^*)}^{2/q}\|u\|_{L^\infty(A_R)}^{1-2/q}.
\]
For $q=2$ the bound follows from $A_R\subset A_R^*$.
\end{proof}

\paragraph{The exterior annuli.}
Let $R\ge1$ and $e_R(t)=\int_{A_R^*}e(x,t)\,dx$. Since $r\sim R$ on $A_R^*$ and $s<2$, we have
\[
 \|u(t)\|_{L^2(A_R^*)}\lesssim R^{s/2}e_R(t)^{1/2},\qquad
 \|\nabla u(t)\|_{L^2(A_R^*)}+R^{-1}\|u(t)\|_{L^2(A_R^*)}\lesssim e_R(t)^{1/2}.
\]
Applying \eqref{orig:annular-interpolation} to $u(t)$, we obtain for $2\le q\le\infty$
\begin{equation}\label{orig:annular-bound}
\begin{aligned}
 \|u(t)\|_{L^q(A_R)}^2
 &\lesssim R^{-2(d-1)(\frac12-\frac1q)+s(\frac12+\frac1q)}e_R(t)\\
 &=R^{-\frac{2d-2-s}{2}+\frac{2d-2+s}{q}}e_R(t).
\end{aligned}
\end{equation}

For $s=1$ and $(1/2,1/q)\in DD'$, squaring the exterior estimate in~\cite[Corollary~7.6]{r23} gives the same power of $R$ as in \eqref{orig:annular-bound}. For $0<s<3/2$ we integrate the local energy in \eqref{orig:annular-bound} using Corollary~\ref{orig:discrete}, which gives
\[
 \int_{\mathbb R}e_R(t)\,dt\le\int_{\mathbb R}\!\int_{B_{4R}}e(x,t)\,dx\,dt\lesssim RE .
\]
After integration in time, the powers of $R=2^j$ in \eqref{orig:annular-bound} are summable over $j\ge0$ precisely when
\[
 1-\frac{2d-2-s}{2}+\frac{2d-2+s}{q}<0
 \quad\Longleftrightarrow\quad
 \frac1q<\frac{2d-4-s}{2(2d-2+s)}.
\]
This determines $q_D$.

\begin{corollary}\label{orig:4.4-cor}
Put
\[
 \frac1{q_D}=\frac{2d-4-s}{2(2d-2+s)},\qquad
 \frac1{q_{D'}}=\frac{d-3}{2d}.
\]
Then
\[
 \|u\|_{L^2(\mathbb R;L^q)}\lesssim_{d,s,q}\|(u_0,u_1)\|_{\mathcal H^1\times L^2},
 \qquad q_D<q\le q_{D'} .
\]
At $q=q_D$, for every $T>0$ we have
\begin{equation}\label{orig:corner}
 \|u\|_{L^2([0,T];L^{q_D})}
 \lesssim_{d,s}\sqrt{1+\log(1+T)}\,\|(u_0,u_1)\|_{\mathcal H^1\times L^2}.
\end{equation}
\end{corollary}
\begin{proof}
We have $q_D<q_{D'}$, since
\[
 \frac1{q_D}-\frac1{q_{D'}}=\frac{(2d-3)(2-s)}{2d(2d-2+s)}>0.
\]
\emph{The unit ball.}
Take a smooth radial cutoff $\rho$ supported in $B_4$ and equal to one on $B_2$. For each $k\in\mathbb Z$ let $u^{(k)}$ solve \eqref{orig:forced-linear} with $f=0$ and
\[
 (u^{(k)},\partial_t u^{(k)})(0)=(u_{0,k},u_{1,k})=\rho(x)(u(x,k),(\partial_t u)(x,k)).
\]
By finite speed of propagation, $u(\cdot,k+t)=u^{(k)}(\cdot,t)$ in $B_1$ for $0\le t\le1$. Since $|x|^{-s}\gtrsim_s 1$ on $B_4$, we have
\[
\begin{aligned}
 \|(u_{0,k},u_{1,k})\|_{\mathcal H^1\times L^2}^2
 &\lesssim \int_{|x|<4}\big(|\partial_t u|^2+|\nabla u|^2+(1+|x|^{-s})|u|^2\big)(x,k)\,dx\\
 &\lesssim_{d,s}\int_{|x|<4} e(x,k)\,dx .
\end{aligned}
\]
Applying \eqref{orig:4.2} to $u^{(k)}$ on $[0,1]$ and then Corollary~\ref{orig:discrete} with radius $4$ and time step $1$, we obtain
\[
\begin{aligned}
 \|u\|_{L^2(\mathbb R;L^{q_{D'}}(B_1))}^2
 &=\sum_{k\in\mathbb Z}\int_0^1\|u^{(k)}(t)\|_{L^{q_{D'}}(B_1)}^2\,dt\\
 &\lesssim_{d,s}\sum_{k\in\mathbb Z}\|(u_{0,k},u_{1,k})\|_{\mathcal H^1\times L^2}^2\\
 &\lesssim_{d,s}\sum_{k\in\mathbb Z}\int_{|x|<4}e(x,k)\,dx\lesssim_{d,s} E .
\end{aligned}
\]
Since $B_1$ has finite measure, the same bound holds for $2\le q\le q_{D'}$.

\emph{The exterior region.}
For $R=2^j$, $j\ge0$, Corollary~\ref{orig:discrete} and conservation of energy give
\[
 \int_{\mathbb R}e_R(t)\,dt\lesssim RE,\qquad
 \int_0^T e_R(t)\,dt\lesssim E\min\{R,T\}.
\]
For $q_D<q\le q_{D'}$, integrating \eqref{orig:annular-bound} in time gives
\[
 \|u\|_{L^2(\mathbb R;L^q(A_R))}^2
 \lesssim R^{1-\frac{2d-2-s}{2}+\frac{2d-2+s}{q}}E
 =R^{-(2d-2+s)(1/q_D-1/q)}E .
\]
We sum over the annuli using $q\ge2$ (including $q=\infty$ for $d=3$) and obtain
\[
\begin{aligned}
 \|u\|_{L^2(\mathbb R;L^q(B_1^c))}^2
 &\le\sum_{j\ge0}\int_{\mathbb R}\|u(t)\|_{L^q(A_{2^j})}^2\,dt\\
 &\lesssim E\sum_{j\ge0}2^{-j(2d-2+s)(1/q_D-1/q)}
 \lesssim_{d,s,q}E .
\end{aligned}
\]
At $q=q_D$ the power of $R$ in \eqref{orig:annular-bound} is $-1$. Including the estimate on $B_1$, we have
\[
\begin{aligned}
 \int_0^T\|u(t)\|_{q_D}^2\,dt
 &\lesssim E+\sum_{j\ge0}2^{-j}\int_0^T e_{2^j}(t)\,dt\\
 &\lesssim E\left(1+\sum_{\substack{j\ge0\\2^j\le T}}1
             +T\sum_{\substack{j\ge0\\2^j>T}}2^{-j}\right)
 \lesssim E\big(1+\log(1+T)\big).
\end{aligned}
\]
By time translation and conservation of energy, \eqref{orig:corner} holds on every interval of length $T$.
\end{proof}

\subsection{Proof of the Strichartz estimates}\label{orig:proof-radial-section}
\paragraph{Interpolation between \texorpdfstring{$p=\infty$ and $p=2$}{p = infinity and p = 2}.}
Let $2<p<\infty$ and $\theta=2/p$. For $q_s\le q_1\le 2^*$ and $q_D<q_2\le q_{D'}$, we combine Proposition~\ref{orig:4.2-prop} and Corollary~\ref{orig:4.4-cor} with the interpolation inequality
\[
 \|u\|_{L^pL^q}
 \le \|u\|_{L^\infty L^{q_1}}^{1-\theta}\|u\|_{L^2L^{q_2}}^\theta,
 \qquad \frac1q=\frac{1-\theta}{q_1}+\frac{\theta}{q_2}.
\]
As $(0,1/q_1)$ and $(1/2,1/q_2)$ vary over $AB$ and $[D',D)$ in Figure~\ref{orig:region}(b), $1/q$ ranges over the interval
\[
 \frac{d-2}{2d}-\frac1{dp}
 =\frac{1-\theta}{2^*}+\frac{\theta}{q_{D'}}
 \le \frac1q < \frac{1-\theta}{q_s}+\frac{\theta}{q_D}
 =\frac{d-1-s/2-2/p}{2d-2+s}.
\]
This proves the estimates strictly below $BD$. To reach $BD$ by the same interpolation we would need $q_1=q_s$ and $q_2=q_D$, but the bound at $D$ in \eqref{orig:corner} grows with $T$. We already have the estimates on $BC$. To see how to go beyond $C$, let us first consider the cubic Coulomb equation for $d=3$.

\paragraph{The cubic Coulomb equation in \texorpdfstring{$d=3$}{d = 3}.}
Consider the equation
\[
 \partial_t^2 u-\Delta u+\frac{u}{|x|}=-|u|^2u.
\]
Li, Luo and Shen~\cite[Proposition~8.3]{r23} proved scattering for radial initial data satisfying the weighted energy condition
\[
 \int_{\mathbb R^3}(1+|x|^\gamma)e(x,0)\,dx<\infty
 \qquad\text{for some }\gamma>0.
\]
To prove scattering for all radial finite-energy data, it suffices by the Duhamel formula to bound
\[
 \big\||u|^2u\big\|_{L^1(\mathbb R;L^2)}
 =\int_{\mathbb R}\|u(t)\|_6^3\,dt.
\]
Here $s=1$ and $C=(3/14,3/14)$. The point $(1/3,1/6)$ corresponding to $(p,q)=(3,6)$ lies beyond $C$ on $BD$, since
\[
 \frac{2}{3}+\frac{5}{6}=\frac32,\qquad \frac13>\frac3{14}.
\]

Let $u$ be a radial solution of the linear or the cubic Coulomb equation in the class of Theorem~\ref{orig:thm-energy}, with conserved energy $E$. By the radial Hardy--Sobolev inequality of Dietze and Nam~\cite[Theorem~3(i), (9)]{dn} with $\theta=1/3$,
\[
 \|u(t)\|_6^3
 \lesssim \left(\|\nabla u(t)\|_2^2-\tfrac14\|u(t)/r\|_2^2\right)^{1/2}
           \|u(t)/r\|_2^2
 \le \|\nabla u(t)\|_2\|u(t)/r\|_2^2 .
\]
For $s=1$, $M$ contains $|u|^2/(4r^2)$. By energy conservation and Lemma~\ref{orig:morawetz},
\begin{equation}\label{orig:coulomb-36}
\begin{aligned}
 \int_{\mathbb R}\|u(t)\|_6^3\,dt
 &\lesssim \sup_{t\in\mathbb R}\|\nabla u(t)\|_2
    \int_{\mathbb R}\!\int_{\mathbb R^3}\frac{|u(x,t)|^2}{|x|^2}\,dx\,dt
 \lesssim E^{3/2}.
\end{aligned}
\end{equation}
This gives the linear estimate at $C_*=(1/3,1/6)$. We shall return to the cubic equation in Section~\ref{orig:scattering-bounds}.

\paragraph{The upper boundary for inverse-power potentials.}
For $d\ge3$ and $0<s<3/2$, $M$ contains $\tfrac{s}{4}|x|^{-1-s}|u|^2$. To apply Lemma~\ref{orig:morawetz} as in \eqref{orig:coulomb-36}, we seek a pair $(p,q)$ for which
\[
 \|u(t)\|_q^p\lesssim
 \|\nabla u(t)\|_2^{p-2}\int_{\mathbb R^d}\frac{|u(x,t)|^2}{|x|^{1+s}}\,dx.
\]
In the proof of \eqref{orig:annular-bound} we used
\[
 \int_{A_R^*}|u(x,t)|^2\,dx\lesssim_s R^s e_R(t),\qquad R\ge1.
\]
To keep $\|u(t)\|_{L^2(A_R^*)}^2$ in the $p$-th power of \eqref{orig:annular-interpolation}, we take $p(1/2+1/q)=2$. We can then sum over $R=2^j$, $j\in\mathbb Z$.

\begin{lemma}[A weighted interpolation inequality for radial functions]\label{orig:weighted-interpolation}
Let $d\ge3$, $2<p<4$ and $q=2p/(4-p)$. Suppose that $u\in\dot H^1(\mathbb R^d)$ is radial and
\[
 \int_{\mathbb R^d}\frac{|u(x)|^2}{|x|^{(d-1)(p-2)}}\,dx<\infty.
\]
Then
\begin{equation}\label{orig:weighted-p}
 \|u\|_q^p\lesssim_{d,p}
 \|\nabla u\|_2^{p-2}\int_{\mathbb R^d}\frac{|u(x)|^2}{|x|^{(d-1)(p-2)}}\,dx.
\end{equation}
\end{lemma}
\begin{proof}
Since $q=2p/(4-p)$, we have
\[
 p\left(\frac12+\frac1q\right)=2,\qquad
 p\left(\frac12-\frac1q\right)=p-2.
\]
For every $R>0$, Hardy's inequality gives
\[
\|\nabla u\|_{L^2(A_R^*)}+R^{-1}\|u\|_{L^2(A_R^*)}
 \lesssim \|\nabla u\|_2+\|u/r\|_2\lesssim_d\|\nabla u\|_2.
\]
Raising \eqref{orig:annular-interpolation} to the power $p$, we obtain
\[
 \|u\|_{L^q(A_R)}^p
 \lesssim R^{-(d-1)(p-2)}\|\nabla u\|_2^{p-2}
             \int_{A_R^*}|u|^2\,dx .
\]
Each $x\ne0$ belongs to at most three annuli $A_{2^j}^*$, and $2^j\sim|x|$ on each of them. Hence
\[
 \sum_{j\in\mathbb Z}2^{-j(d-1)(p-2)}\mathbf1_{A_{2^j}^*}(x)
 \lesssim_{d,p}|x|^{-(d-1)(p-2)}.
\]
Since $p/q=(4-p)/2<1$, we have
\begin{align*}
 \|u\|_q^p
 &=\left(\sum_{j\in\mathbb Z}\|u\|_{L^q(A_{2^j})}^q\right)^{p/q}
 \le \sum_{j\in\mathbb Z}\|u\|_{L^q(A_{2^j})}^p\\
 &\lesssim_{d,p}\|\nabla u\|_2^{p-2}\sum_{j\in\mathbb Z}2^{-j(d-1)(p-2)}
       \int_{A_{2^j}^*}|u(x)|^2\,dx\\
 &=\|\nabla u\|_2^{p-2}
 \int_{\mathbb R^d}|u(x)|^2
 \sum_{j\in\mathbb Z}2^{-j(d-1)(p-2)}\mathbf1_{A_{2^j}^*}(x)\,dx\\
 &\lesssim_{d,p}\|\nabla u\|_2^{p-2}
 \int_{\mathbb R^d}\frac{|u(x)|^2}{|x|^{(d-1)(p-2)}}\,dx .\qedhere
\end{align*}
\end{proof}
For $d=4$ and $(p,q)=(3,6)$ the weight in \eqref{orig:weighted-p} is $|x|^{-3}$. We shall use this case in Section~\ref{orig:scattering-bounds}.

\begin{proof}[Completion of the proof of Theorem~\ref{orig:thm-linear}]
We return to \eqref{orig:forced-linear} with $f=0$. It remains to prove the estimates on $(C,C_*]$. To obtain the weight $|x|^{-1-s}$ in \eqref{orig:weighted-p}, we take
\[
 p_*=2+\frac{1+s}{d-1},\qquad \frac1{q_*}=\frac2{p_*}-\frac12 .
\]
We have $2<p_*<4$ and $(d-1)(p_*-2)=1+s$. By Lemma~\ref{orig:morawetz}, $|x|^{-(1+s)/2}u(t)\in L^2$ for almost every $t$. For such $t$, \eqref{orig:weighted-p} gives
\[
 \|u(t)\|_{q_*}^{p_*}\lesssim_{d,s}
   \|\nabla u(t)\|_2^{p_*-2}\int_{\mathbb R^d}\frac{|u(x,t)|^2}{|x|^{1+s}}\,dx.
\]
To locate $(1/p_*,1/q_*)$ in Figure~\ref{orig:region}, observe that
\[
 \frac2{p_*}+\frac{2d-2+s}{q_*}=d-1-\frac s2,\qquad
 p_s-p_*=\frac{(1+s)(2d-2+s)}{(d-1)(2d-2-s)}>0.
\]
Thus $C_*=(1/p_*,1/q_*)$ lies beyond $C$ on the line through $B$ and $C$. For $p_*<p<\infty$, we interpolate between $L^{q_s}$ and $L^{q_*}$ at this fixed time $t$, taking
\[
 \frac1q=\left(1-\frac{p_*}{p}\right)\frac1{q_s}+\frac{p_*}{p}\frac1{q_*}
=\frac{d-1-s/2-2/p}{2d-2+s}.
\]
By H\"older's inequality and \eqref{orig:fixed-time},
\begin{equation}\label{orig:allscale}
\begin{aligned}
 \|u(t)\|_q^p
 &\le\|u(t)\|_{q_s}^{p-p_*}\|u(t)\|_{q_*}^{p_*}\\
 &\lesssim_{d,s,p}\|u(t)\|_{\mathcal H^1}^{p-2}
          \int_{\mathbb R^d}\frac{|u(x,t)|^2}{|x|^{1+s}}\,dx .
\end{aligned}
\end{equation}
Estimate \eqref{orig:allscale} also holds at $p=p_*$. Its proof uses only the radial symmetry of $u(t)\in\mathcal H^1$ and the condition $|x|^{-(1+s)/2}u(t)\in L^2$, so we can apply it to the nonlinear solutions in Section~\ref{orig:scattering-bounds}. Integrating in time and using energy conservation and Lemma~\ref{orig:morawetz}, we obtain
\[
 \int_{\mathbb R}\|u(t)\|_q^p\,dt
 \lesssim_{d,s,p} E^{(p-2)/2}\int_{\mathbb R}\!\int_{\mathbb R^d}
                 \frac{|u(x,t)|^2}{|x|^{1+s}}\,dx\,dt
 \lesssim_{d,s,p} E^{p/2}.
\]

\emph{Inhomogeneous estimates.} Let $u$ solve \eqref{orig:forced-linear} with $(u_0,u_1)=(0,0)$ and radial $f\in L^1(\mathbb R;L^2(\mathbb R^d))$. For $t\ge0$ we have
\[
 u(t)=\int_0^t S_P(t-\tau)(0,f(\tau))\,d\tau
  =\int_0^\infty\mathbf1_{\{t\ge\tau\}}S_P(t-\tau)(0,f(\tau))\,d\tau.
\]
By Minkowski's inequality and the estimate for $S_P(\cdot)(0,f(\tau))$,
\[
 \|u\|_{L^pL^q(\mathbb R_+\times\mathbb R^d)}
 \le \int_0^\infty\|\mathbf1_{\{t\ge\tau\}}S_P(t-\tau)(0,f(\tau))\|_{L^pL^q(\mathbb R_+\times\mathbb R^d)}\,d\tau
 \lesssim\int_0^\infty\|f(\tau)\|_2\,d\tau.
\]
For $t\le0$ we use
\[
 u(t)=-\int_{-\infty}^0\mathbf1_{\{t\le\tau\}}S_P(t-\tau)(0,f(\tau))\,d\tau .
\]
Applying the same estimate on $\mathbb R_-$ and adding the bound for $S_P(t)(u_0,u_1)$ proves Theorem~\ref{orig:thm-linear}.
\end{proof}

\begin{remark}\label{orig:necessary-radial}
By energy conservation, \eqref{orig:fixed-time} gives the estimates on $AB$. Conversely, for $u_1=0$ the $L^\infty_tL^q_x$ bound implies \eqref{orig:fixed-time} at $t=0$ by lower semicontinuity, since $u(t)\to u_0$ in $L^{2^*}$.

Testing this embedding on a fixed smooth radial bump rescaled to balls shrinking to the origin forces $q\le 2^*$. For the other endpoint, we rescale a smooth profile to a shell of radius $R$ and width $R^{s/2}$ so that the gradient and potential energies are comparable. Letting $R\to\infty$ gives $q\ge q_s$. Thus the range on $AB$ is sharp.
\end{remark}

\section{Scattering for the defocusing equation}\label{orig:sec5}
In this section we assume $3\le d\le5$, $0<s<3/2$ and $1<\kappa\le\kappa_e=1+4/(d-2)$. We first prove global well-posedness for \eqref{orig:defocus}. We assume radial symmetry only in the scattering arguments of Sections~\ref{orig:scattering-interpolation} and~\ref{orig:scattering-bounds}.

\subsection{Well-posedness of the defocusing equation}
In the energy-subcritical case, conservation of energy allows us to repeat the local argument on intervals of the same length. At the critical power we also need to rule out concentration of energy, which we do in Appendix~B.

\begin{proposition}\label{orig:prop-global}
Let $(u_0,u_1)\in(\mathcal H^1\cap L^{\kappa+1})(\mathbb R^d)\times L^2(\mathbb R^d)$. Then \eqref{orig:defocus} has a unique global strong solution $u$ with
\[
 (u,\partial_t u)\in C\big(\mathbb R;(\mathcal H^1\cap L^{\kappa+1})\times L^2\big),\qquad
 u\in L^{p_\kappa}_{\rm loc}(\mathbb R;L^{2\kappa}),
\]
where
\[
 p_\kappa=
 \begin{cases}
 \infty, & 2\kappa\le 2^*,\\[2pt]
 \dfrac{2\kappa}{(d-2)\kappa-d}, & 2\kappa>2^*,
 \end{cases}
 \qquad 2^*=\frac{2d}{d-2}.
\]
The solution $u$ conserves energy. On every bounded time interval, $u$ depends continuously on $(u_0,u_1)$.
\end{proposition}

\paragraph{Local linear estimates.} Let $I=[0,T]$ with $0<T\le1$. Since $\|F(u(t))\|_2=\|u(t)\|_{2\kappa}^{\kappa}$ and $p_\kappa\ge\kappa$, we need an estimate in $L^{p_\kappa}(I;L^{2\kappa})$. Let $v$ solve $(\partial_t^2+H_s)v=f$ on $I$ with initial data $(v_0,v_1)\in\mathcal H^1\times L^2$ and $f\in L^1(I;L^2)$. To estimate $Vv=|x|^{-s}v$, fix $(p,q)$ in terms of $d,s$ so that
\[
 2<p<\kappa_e,\qquad s<1+\frac1p,\qquad \frac1p+\frac d q=\frac{d-2}{2}.
\]
By Section~2, $Vv\in L^1(I;L^2)$. Divide $I$ into equal subintervals $I_j=[t_j,t_{j+1}]$. Since $V^2\le V$ on $B_1^c$,
\[
 \|Vv\|_{L^1(I_j;L^2)}
 \lesssim |I_j|^{1-1/p}\|v\|_{L^p(I_j;L^q)}+|I_j|\|V^{1/2}v\|_{L^\infty(I_j;L^2)}.
\]
In the estimate of Proposition~\ref{orig:free-est} for $\partial_t^2v-\Delta v=f-Vv$, we can thus absorb $C|I_j|^{1-1/p}\|v\|_{L^p(I_j;L^q)}$ if $|I_j|$ is sufficiently small depending only on $d,s$. Since $T\le1$, we need only a bounded number of intervals. Summing over $j$ and using the linear energy estimate gives
\[
 \|(v,\partial_t v)\|_{C(I;\mathcal H^1\times L^2)}
 +\|v\|_{L^p(I;L^q)}+\|Vv\|_{L^1(I;L^2)}
 \lesssim_{d,s} \|(v_0,v_1)\|_{\mathcal H^1\times L^2}+\|f\|_{L^1(I;L^2)}.
\]
For $2\kappa>2^*$, the pair $(p_\kappa,2\kappa)$ satisfies \eqref{orig:2.5} and $1/p_\kappa+d/(2\kappa)=(d-2)/2$. Applying Proposition~\ref{orig:free-est} to $\partial_t^2v-\Delta v=f-Vv$ on $I$ gives
\[
 \|v\|_{L^{p_\kappa}(I;L^{2\kappa})}
 \lesssim_{d,s,\kappa} \|(v_0,v_1)\|_{\mathcal H^1\times L^2}+\|f\|_{L^1(I;L^2)}.
\]
Suppose $2\kappa\le2^*$ and $v_0\in L^{\kappa+1}$. Since $v(t)-v_0=\int_0^t\partial_t v(\tau)\,d\tau$ in $L^2$,
\[
\begin{aligned}
 \|v_0\|_{2\kappa}&\lesssim\|v_0\|_{\kappa+1}+\|\nabla v_0\|_2,\\
 \|v(t)-v_0\|_{2\kappa}&\lesssim T\|\partial_t v\|_{L^\infty(I;L^2)}+\|\nabla(v(t)-v_0)\|_2.
\end{aligned}
\]
Hence
\[
 \|v\|_{L^\infty(I;L^{2\kappa})}
 \lesssim_{d,s,\kappa}\|(v_0,v_1)\|_{\mathcal H^1\times L^2}
       +\|v_0\|_{\kappa+1}+\|f\|_{L^1(I;L^2)}.
\]

\begin{lemma}[Local well-posedness]\label{orig:lem-local}
Let $1<\kappa\le\kappa_e$ and $(u_0,u_1)\in(\mathcal H^1\cap L^{\kappa+1})\times L^2$. There exists $T>0$ such that \eqref{orig:defocus} has a unique strong solution $u$ on $I=[0,T]$ with
\[
 (u,\partial_t u)\in C\big(I;(\mathcal H^1\cap L^{\kappa+1})\times L^2\big),\qquad
 u\in L^{p_\kappa}(I;L^{2\kappa}).
\]
The solution $u$ depends continuously on $(u_0,u_1)$ in the above norms.
\begin{enumerate}[label=\textup{(\roman*)},topsep=4pt,itemsep=3pt]
\item If $\kappa<\kappa_e$, then for each $M>0$ we may choose $T=T(d,s,\kappa,M)>0$ uniformly for all data satisfying
\[
 \|(u_0,u_1)\|_{\mathcal H^1\times L^2}+\|u_0\|_{\kappa+1}\le M .
\]
\item If $\kappa=\kappa_e$, then $p_\kappa=\kappa$ and $\kappa+1=2^*$. By Sobolev embedding, it suffices to assume $(u_0,u_1)\in\mathcal H^1\times L^2$. In general, $T$ may depend on $(u_0,u_1)$. There exist $\varepsilon_0,T_0>0$, depending only on $d,s$, such that $u$ exists on $[-T_0,T_0]$ whenever
\[
 \|(u_0,u_1)\|_{\mathcal H^1\times L^2}\le\varepsilon_0 .
\]
\end{enumerate}
\end{lemma}
\begin{proof}
For $I=[0,T]$, $0<T\le1$, define
\[
 (\mathcal Tu)(t)=S_P(t)(u_0,u_1)-\int_0^t S_P(t-\tau)(0,F(u(\tau)))\,d\tau .
\]
By H\"older's inequality,
\[
\begin{aligned}
 \|F(u)\|_{L^1(I;L^2)}
 &=\int_0^T\|u(t)\|_{2\kappa}^\kappa\,dt
 \le T^{1-\kappa/p_\kappa}\|u\|_{L^{p_\kappa}(I;L^{2\kappa})}^\kappa,\\
 \|F(u)-F(v)\|_{L^1(I;L^2)}
 &\lesssim_\kappa T^{1-\kappa/p_\kappa}
 \big(\|u\|_{L^{p_\kappa}(I;L^{2\kappa})}^{\kappa-1}
     +\|v\|_{L^{p_\kappa}(I;L^{2\kappa})}^{\kappa-1}\big)
 \|u-v\|_{L^{p_\kappa}(I;L^{2\kappa})}.
\end{aligned}
\]
For $u,v$ in the closed ball of radius $2\delta$ about zero in $L^{p_\kappa}(I;L^{2\kappa})$, the local linear estimates give
\[
\begin{aligned}
 \|\mathcal Tu\|_{L^{p_\kappa}(I;L^{2\kappa})}
 &\le \|S_P(\cdot)(u_0,u_1)\|_{L^{p_\kappa}(I;L^{2\kappa})}
      +CT^{1-\kappa/p_\kappa}\delta^\kappa,\\
 \|\mathcal Tu-\mathcal Tv\|_{L^{p_\kappa}(I;L^{2\kappa})}
 &\le CT^{1-\kappa/p_\kappa}\delta^{\kappa-1}\|u-v\|_{L^{p_\kappa}(I;L^{2\kappa})}.
\end{aligned}
\]
Thus $\mathcal T$ maps the ball into itself and is a contraction if
\[
 \|S_P(\cdot)(u_0,u_1)\|_{L^{p_\kappa}(I;L^{2\kappa})}<\delta,\qquad
 CT^{1-\kappa/p_\kappa}\delta^{\kappa-1}\le\tfrac12,
\]
where $C$ depends only on $d,s,\kappa$.

\emph{(i) $\kappa<\kappa_e$.} In this case
\[
 \|S_P(\cdot)(u_0,u_1)\|_{L^{p_\kappa}([0,1];L^{2\kappa})}\le C_{d,s,\kappa}M,\qquad
 1-\frac{\kappa}{p_\kappa}
 =\min\left\{1,\frac{d+2-(d-2)\kappa}{2}\right\}>0 .
\]
We take $\delta=2C_{d,s,\kappa}M$ and then choose $T=T(d,s,\kappa,M)$ sufficiently small.

\emph{(ii) $\kappa=\kappa_e$.} Since $p_\kappa=\kappa$, we first choose $\delta>0$ so that $C\delta^{\kappa-1}\le1/2$. The local linear estimate gives
\[
 \|S_P(\cdot)(u_0,u_1)\|_{L^\kappa([0,1];L^{2\kappa})}
 \le C_{d,s}\|(u_0,u_1)\|_{\mathcal H^1\times L^2}.
\]
We can therefore choose $T$ so that
\[
 \int_0^T\|S_P(t)(u_0,u_1)\|_{2\kappa}^\kappa\,dt<\delta^\kappa .
\]
Choose $\varepsilon_0>0$ so that $C_{d,s}\varepsilon_0<\delta$. If $\|(u_0,u_1)\|_{\mathcal H^1\times L^2}\le\varepsilon_0$, the last inequality holds with $T=1$ for both $(u_0,u_1)$ and $(u_0,-u_1)$. By time reversal we may take $T_0=1$.

In either case the iterates starting from $S_P(\cdot)(u_0,u_1)$ converge to a fixed point $u$. Since $F(u)\in L^1(I;L^2)$, the Duhamel formula gives
\[
 (u,\partial_t u)\in C(I;\mathcal H^1\times L^2),\qquad
 u(t)-u_0=\int_0^t\partial_t u(\tau)\,d\tau\quad\text{in }L^2 .
\]
Thus $u-u_0\in C(I;H^1)$ and $u\in C(I;L^{\kappa+1})$.

To prove uniqueness, let $u,v$ be any two strong solutions of \eqref{orig:defocus} on $I$. Since $F(u),F(v)\in L^1(I;L^2)$, the local linear estimates give $u,v\in L^{p_\kappa}(I;L^{2\kappa})$. Subdivide $I$ into intervals $I_j=[t_j,t_{j+1}]$ on which
\[
 |I_j|^{1-\kappa/p_\kappa}
 \big(\|u\|_{L^{p_\kappa}(I_j;L^{2\kappa})}^{\kappa-1}
     +\|v\|_{L^{p_\kappa}(I_j;L^{2\kappa})}^{\kappa-1}\big)
\]
is sufficiently small. For $\kappa<\kappa_e$ we have $1-\kappa/p_\kappa>0$, even when $p_\kappa=\infty$. For $\kappa=\kappa_e$ we have $p_\kappa=\kappa$ and
\[
 \int_{I_j}\big(\|u(t)\|_{2\kappa}^\kappa+\|v(t)\|_{2\kappa}^\kappa\big)\,dt
 \longrightarrow0\qquad(|I_j|\to0).
\]
For $w=u-v$ we have
\[
 (\partial_t^2+H_s)w=F(v)-F(u),\qquad
 w(t)-w(t_j)=\int_{t_j}^t\partial_t w(\tau)\,d\tau .
\]
By the linear estimates and Sobolev embedding, after absorbing the term in $\|w\|_{L^{p_\kappa}(I_j;L^{2\kappa})}$, we obtain
\[
\begin{aligned}
 &\|(w,\partial_t w)\|_{C(I_j;\mathcal H^1\times L^2)}
 +\|w\|_{L^{p_\kappa}(I_j;L^{2\kappa})}+\|w\|_{C(I_j;L^{\kappa+1})}\\
 &\qquad\lesssim\|(w,\partial_t w)(t_j)\|_{\mathcal H^1\times L^2}+\|w(t_j)\|_{\kappa+1}.
\end{aligned}
\]
If $(w,\partial_t w)(0)=(0,0)$, iteration gives $w=0$ on $I$. For $(v_0,v_1)$ sufficiently close to $(u_0,u_1)$ in $(\mathcal H^1\cap L^{\kappa+1})\times L^2$, we still have
\[
 \|S_P(\cdot)(v_0,v_1)\|_{L^{p_\kappa}(I;L^{2\kappa})}<\delta .
\]
The solutions $u$ and $v$ for the two sets of data thus have norm at most $2\delta$ in $L^{p_\kappa}(I;L^{2\kappa})$. Since $CT^{1-\kappa/p_\kappa}\delta^{\kappa-1}\le1/2$, we can absorb the term in $\|u-v\|_{L^{p_\kappa}(I;L^{2\kappa})}$ on all of $I$. This proves continuous dependence.

For $(\partial_t^2+H_s)v+F(v)=f$ with $f\in L^1(I;L^2)$, the same argument gives the estimate on $I_j$ with $\|f\|_{L^1(I_j;L^2)}$ added to the right.
\end{proof}

\paragraph{Stability at the critical power.} Let $u$ be a strong solution of \eqref{orig:defocus} with $\kappa=\kappa_e$ and fix a compact interval $I=[a,b]$ in its lifespan. For $(v_0,v_1)\in\mathcal H^1\times L^2$ and $f\in L^1(I;L^2)$, consider
\[
 (\partial_t^2+H_s)v+F(v)=f,\qquad (v,\partial_t v)(a)=(v_0,v_1).
\]
To construct $v$ on all of $I$, it suffices to solve the equation for $w=u-v$,
\[
 \begin{aligned}
  (\partial_t^2+H_s)w&=F(u-w)-F(u)-f,\\
  (w,\partial_t w)(a)&=(u(a)-v_0,\partial_t u(a)-v_1).
 \end{aligned}
\]
Following Kenig~\cite[Theorem~1.12]{kenig-perturbation}, we fix $\delta>0$ sufficiently small and choose $a=t_0<\cdots<t_N=b$ so that
\[
 I_j=[t_j,t_{j+1}],\qquad |I_j|\le1,\qquad \|u\|_{L^\kappa(I_j;L^{2\kappa})}\le\delta.
\]
For $w,\widetilde w$ in the closed ball of radius $\delta$ about zero in $L^\kappa(I_j;L^{2\kappa})$,
\[
 \|F(u-w)-F(u-\widetilde w)\|_{L^1(I_j;L^2)}
 \lesssim_\kappa \delta^{\kappa-1}\|w-\widetilde w\|_{L^\kappa(I_j;L^{2\kappa})}.
\]
Thus the contraction argument of Lemma~\ref{orig:lem-local} applies to $w$ whenever
\[
 C\big(\|(w,\partial_t w)(t_j)\|_{\mathcal H^1\times L^2}+\|f\|_{L^1(I_j;L^2)}\big)\le\delta/2.
\]
Taking $\widetilde w=0$ and using the pair $(p,q)$ fixed in the local linear estimates, we obtain after absorption
\[
 \begin{aligned}
 &\|(w,\partial_t w)\|_{C(I_j;\mathcal H^1\times L^2)}
  +\|w\|_{L^\kappa(I_j;L^{2\kappa})}+\|w\|_{L^p(I_j;L^q)}\\
 &\qquad\le C\big(\|(w,\partial_t w)(t_j)\|_{\mathcal H^1\times L^2}+\|f\|_{L^1(I_j;L^2)}\big)\\
 &\qquad\le C^{j+1}\big(\|(w,\partial_t w)(a)\|_{\mathcal H^1\times L^2}+\|f\|_{L^1([a,t_{j+1}];L^2)}\big),
 \end{aligned}
\]
where $C\ge1$ is independent of $j$. The last inequality follows by iteration at the subdivision times. Since $N$ is fixed by $u$ and $I$, we obtain a unique strong solution $v=u-w$ on $I$ whenever
\[
 \|(u(a)-v_0,\partial_t u(a)-v_1)\|_{\mathcal H^1\times L^2}
 +\|f\|_{L^1(I;L^2)}\le \frac{\delta}{2C^N}.
\]
Summing the estimates on $I_j$, we obtain
\[
\begin{aligned}
 &\|(w,\partial_t w)\|_{C(I;\mathcal H^1\times L^2)}
  +\|w\|_{L^\kappa(I;L^{2\kappa})}+\|w\|_{L^p(I;L^q)}\\
 &\qquad\lesssim_{u,I}\|(u(a)-v_0,\partial_t u(a)-v_1)\|_{\mathcal H^1\times L^2}+\|f\|_{L^1(I;L^2)} .
\end{aligned}
\]
Taking $f=0$ and arguing in both time directions gives continuous dependence on compact intervals.

\paragraph{The local energy identity.}
Let $u$ be a strong solution of \eqref{orig:defocus} with $1<\kappa\le\kappa_e$. Fix a compact interval $I=[a,b]\subset I_{\max}$. By the local estimates, $Vu,F(u)\in L^1(I;L^2)$. Let $u_\varepsilon=J_\varepsilon u$, where $J_\varepsilon$ denotes convolution in $x$ with a standard mollifier supported in $B_\varepsilon$. For fixed $\varepsilon>0$,
\[
 \nabla\partial_t u_\varepsilon,\Delta u_\varepsilon\in C(I;L^2),\qquad
 \partial_t^2u_\varepsilon=\Delta u_\varepsilon-J_\varepsilon(Vu+F(u))\in L^1(I;L^2).
\]
Hence
\[
\begin{aligned}
 \partial_t\frac{|\partial_t u_\varepsilon|^2+|\nabla u_\varepsilon|^2}{2}
 -\operatorname{div}\big((\partial_t u_\varepsilon)\nabla u_\varepsilon\big)
 &=(\partial_t^2 u_\varepsilon-\Delta u_\varepsilon)\partial_t u_\varepsilon\\
 &=-J_\varepsilon(Vu+F(u))\partial_t u_\varepsilon .
\end{aligned}
\]
As $\varepsilon\downarrow0$,
\[
\begin{aligned}
 (\nabla u_\varepsilon,\partial_t u_\varepsilon)
 &\longrightarrow(\nabla u,\partial_t u)
 &&\text{in }C(I;L^2),\\
 J_\varepsilon(Vu+F(u))
 &\longrightarrow Vu+F(u)
 &&\text{in }L^1(I;L^2),\\
 J_\varepsilon(Vu+F(u))\partial_t u_\varepsilon
 &\longrightarrow(Vu+F(u))\partial_t u
 &&\text{in }L^1(I\times\mathbb R^d).
\end{aligned}
\]
Consequently,
\[
 \partial_t\frac{|\partial_t u|^2+|\nabla u|^2}{2}
 -\operatorname{div}\big((\partial_t u)\nabla u\big)=-(Vu+F(u))\partial_t u
 \quad\text{in }\mathcal D'(\mathbb R^d\times(a,b)).
\]

As $u,\partial_t u\in L^2(B_R\times I)$ for every $R>0$, we have $u(x,\cdot)\in H^1(I)$ for almost every $x$. Since
\[
 \int_a^b\!\int_{\mathbb R^d}(V|u|+|u|^\kappa)|\partial_t u|\,dx\,dt
 \le \big(\|Vu\|_{L^1(I;L^2)}+\|F(u)\|_{L^1(I;L^2)}\big)
     \|\partial_t u\|_{L^\infty(I;L^2)}<\infty,
\]
the chain rule in $t$ gives
\[
\begin{aligned}
 \partial_t e
 &=\operatorname{div}\big((\partial_t u)\nabla u\big)
   -(Vu+F(u))\partial_t u
   +\partial_t\left(\frac{V|u|^2}{2}+\frac{|u|^{\kappa+1}}{\kappa+1}\right)\\
 &=\operatorname{div}\big((\partial_t u)\nabla u\big).
\end{aligned}
\]
Take a smooth cutoff $0\le\chi_R\le1$ equal to one on $B_R$, zero outside $B_{2R}$, with $|\nabla\chi_R|\lesssim R^{-1}$. For $t\in I$ we have
\[
\begin{aligned}
 \left|\int_{\mathbb R^d}\chi_R(x)\big(e(x,t)-e(x,a)\big)\,dx\right|
 &=\left|\int_a^t\int_{\mathbb R^d}(\partial_t u)(x,\tau)\nabla u(x,\tau)\cdot\nabla\chi_R(x)\,dx\,d\tau\right|\\
 &\lesssim \frac{|I|}{R}\|\partial_t u\|_{L^\infty(I;L^2)}\|\nabla u\|_{L^\infty(I;L^2)} .
\end{aligned}
\]
Since $e\in C(I;L^1)$ by the local theory, letting $R\to\infty$ gives conservation of energy on $I$.

\paragraph{Energy in expanding balls and finite propagation.} Fix $x_0\in\mathbb R^d$. Write $r=|x-x_0|$ and $\partial_r u=(x-x_0)\cdot\nabla u/r$. We have
\[
 e+(\partial_t u)(\partial_r u)
 =\tfrac12|\partial_t u+\partial_r u|^2
 +\tfrac12\big(|\nabla u|^2-|\partial_r u|^2\big)
 +\frac{|u|^2}{2|x|^s}+\frac{|u|^{\kappa+1}}{\kappa+1}\ge0.
\]
Take $t_1<t_2$ in $I$ and $R$ such that $R+t_1>0$. Choose a smooth nonincreasing function $\chi$ equal to one on $(-\infty,0]$ and zero on $[1,\infty)$. For $\psi_\varepsilon=\chi((r-R-t)/\varepsilon)$, the local energy identity gives
\[
 \frac{d}{dt}\int\psi_\varepsilon e\,dx
 =-\varepsilon^{-1}\int\chi'((r-R-t)/\varepsilon)(e+(\partial_t u)(\partial_r u))\,dx\ge0.
\]
Integrating from $t_1$ to $t_2$ and letting $\varepsilon\downarrow0$, we obtain
\begin{equation}\label{orig:expanding}
 \int_{|x-x_0|<R+t_2}e(x,t_2)\,dx\ge\int_{|x-x_0|<R+t_1}e(x,t_1)\,dx .
\end{equation}
Taking $x_0=0$ and using energy conservation, time translation and time reversal, we have, for $t_0,t\in I$ and $R_1>0$,
\[
 \int_{|x|>R_1+|t-t_0|}e(x,t)\,dx\le\int_{|x|>R_1}e(x,t_0)\,dx .
\]
In particular, for $R>|I|$,
\[
 \sup_{t\in I}\int_{|x|>R}e(x,t)\,dx
 \le\int_{|x|>R-|I|}e(x,t_0)\,dx\longrightarrow0
 \qquad(R\to\infty).
\]

Let $u,v$ be solutions of \eqref{orig:defocus} on $I$ with $(u-v,\partial_t(u-v))(t_0)=(0,0)$ on $B(x_0,R)$ for some $t_0\in I$. The linear solutions used to start the iterations in Lemma~\ref{orig:lem-local} agree in $|x-x_0|<R-|t-t_0|$ by Section~2. Since $F$ acts pointwise, the iterates agree in this cone at every step by finite propagation for the linear equation. Passing to the limit on successive short intervals gives
\[
 u(t)=v(t)\quad\text{a.e. in }B(x_0,R-|t-t_0|),\qquad t\in I,\quad |t-t_0|<R.
\]
If $(u-v,\partial_t(u-v))(t_0)=(0,0)$ outside $B(x_0,R)$, the same argument gives $u(t)=v(t)$ almost everywhere on $\{|x-x_0|>R+|t-t_0|\}$ for each $t\in I$.

\paragraph{Global existence.} Suppose $\kappa<\kappa_e$. For every $t\in I_{\max}$, energy conservation gives
\[
 \|(u(t),\partial_t u(t))\|_{\mathcal H^1\times L^2}+\|u(t)\|_{\kappa+1}
 \lesssim_\kappa E^{1/2}+E^{1/(\kappa+1)}.
\]
By Lemma~\ref{orig:lem-local}\,(i), $[t-T,t+T]\subset I_{\max}$ for all $t\in I_{\max}$ with the same $T=T(d,s,\kappa,E)>0$. Hence $I_{\max}=\mathbb R$.

At $\kappa=\kappa_e$ we chose $T$ in the proof of Lemma~\ref{orig:lem-local}\,(ii) so that $\|S_P(\cdot)(u_0,u_1)\|_{L^\kappa([0,T];L^{2\kappa})}<\delta$. For large data this choice depends on $(u_0,u_1)$. Following Grillakis~\cite{r13} and Shatah--Struwe~\cite{r39}, we prove in Appendix~B that the energy cannot concentrate at a finite endpoint of $I_{\max}$. The small-data assertion of Lemma~\ref{orig:lem-local}\,(ii) and finite propagation then allow us to extend $u$ past that endpoint. This completes the proof of Proposition~\ref{orig:prop-global}.

\subsection{Scattering by interpolation}\label{orig:scattering-interpolation}
The proof of Theorem~\ref{orig:thm-scattering} combines the decay of $\|u(t)\|_{\kappa+1}$ in Theorem~\ref{orig:thm-energy}\,(c) with the radial Strichartz estimates of Theorem~\ref{orig:thm-linear}. For the global solution $u$ of Proposition~\ref{orig:prop-global} and any interval $I\subset\mathbb R$, we have
\[
 \|F(u)\|_{L^1(I;L^2)}
 =\int_I\|u(t)\|_{2\kappa}^{\kappa}\,dt
 =\|u\|_{L^\kappa(I;L^{2\kappa})}^{\kappa}.
\]
If $F(u)\in L^1(\mathbb R_+;L^2)$, let
\[
 (\phi,\psi)=(u_0,u_1)-\int_0^\infty\vec S_P(-\tau)(0,F(u(\tau)))\,d\tau\in\mathcal H^1\times L^2 .
\]
The integral converges absolutely in $\mathcal H^1\times L^2$ since $\vec S_P(-\tau)$ preserves the energy norm. By the Duhamel formula,
\[
 (u(t),\partial_t u(t))-\vec S_P(t)(\phi,\psi)
 =\int_t^\infty\vec S_P(t-\tau)(0,F(u(\tau)))\,d\tau .
\]
Hence
\[
 \|(u(t),\partial_t u(t))-\vec S_P(t)(\phi,\psi)\|_{\mathcal H^1\times L^2}\le\int_t^\infty\|F(u(\tau))\|_2\,d\tau\longrightarrow0\quad(t\to+\infty).
\]
By time reversal, $F(u)\in L^1(\mathbb R_-;L^2)$ implies scattering as $t\to-\infty$. The following lemma gives a sufficient condition for $F(u)\in L^1(\mathbb R_+;L^2)$.
\begin{lemma}\label{orig:lem-abstract}
Let $(p,q)$ be as in Theorem~\ref{orig:thm-linear}. Let $1\le\widetilde p,\widetilde q\le\infty$ and $0<\zeta<\kappa$ satisfy
\[
 \left(1,\frac12\right)=
 \zeta\left(\frac1p,\frac1q\right)
 +(\kappa-\zeta)\left(\frac1{\widetilde p},\frac1{\widetilde q}\right).
\]
If $u$ is a radial strong solution of \eqref{orig:defocus} with finite energy $E$ and
\[
 \lim_{T\to\infty}\|u\|_{L^{\widetilde p}([T,\infty);L^{\widetilde q})}=0,
\]
then $u\in L^p(\mathbb R_+;L^q)$ and $F(u)\in L^1(\mathbb R_+;L^2)$. In particular, $u$ scatters as $t\to+\infty$.
\end{lemma}
\begin{proof}
On any interval $I$ we have
\begin{equation}\label{orig:scatter-product}
 \|F(u)\|_{L^1(I;L^2)}
 \le \|u\|_{L^p(I;L^q)}^\zeta
 \|u\|_{L^{\widetilde p}(I;L^{\widetilde q})}^{\kappa-\zeta}.
\end{equation}
For $I=[T,T']$, $0\le T<T'<\infty$, Proposition~\ref{orig:prop-global} gives $F(u)\in L^1(I;L^2)$. The solution of
\[
 (\partial_t^2+H_s)v=-\mathbf 1_I F(u),\qquad
 (v,\partial_t v)(T)=(u,\partial_t u)(T)
\]
agrees with $u$ on $I$ by uniqueness for the linear equation. Theorem~\ref{orig:thm-linear} and conservation of energy for $u$ give
\begin{equation}\label{orig:scatterbootstrap}
\begin{aligned}
 \|u\|_{L^p(I;L^q)}
 &\le C E^{1/2}+C\|F(u)\|_{L^1(I;L^2)}\\
 &\le C E^{1/2}+C\|u\|_{L^p(I;L^q)}^\zeta
       \|u\|_{L^{\widetilde p}(I;L^{\widetilde q})}^{\kappa-\zeta}.
\end{aligned}
\end{equation}
Here $C$ is independent of $T$ and $T'$. We may assume $E>0$. Choose $T$ so large that
\begin{equation}\label{orig:scattereps}
 (2CE^{1/2})^\zeta
 \|u\|_{L^{\widetilde p}([T,\infty);L^{\widetilde q})}^{\kappa-\zeta}
 <E^{1/2}.
\end{equation}
If $p=\infty$, then $q_s\le q\le 2^*$ and \eqref{orig:fixed-time} gives $\sup_{t\ge0}\|u(t)\|_q\lesssim E^{1/2}$.

Suppose that $p<\infty$. The norm $\|u\|_{L^p([T,T'];L^q)}$ is continuous in $T'$ and vanishes at $T'=T$. If it reached $2CE^{1/2}$, then \eqref{orig:scatterbootstrap} and \eqref{orig:scattereps} would give
\[
 2CE^{1/2}\le CE^{1/2}+C(2CE^{1/2})^\zeta
 \|u\|_{L^{\widetilde p}([T,\infty);L^{\widetilde q})}^{\kappa-\zeta}
 <2CE^{1/2}.
\]
Thus $\|u\|_{L^p([T,\infty);L^q)}\le 2CE^{1/2}$.

In both cases, \eqref{orig:scatter-product} gives $F(u)\in L^1([T,\infty);L^2)$. On $[0,T]$, Proposition~\ref{orig:prop-global} gives $F(u)\in L^1([0,T];L^2)$, and the first inequality in \eqref{orig:scatterbootstrap} gives $u\in L^p([0,T];L^q)$. Hence $u$ scatters as $t\to+\infty$.
\end{proof}

For the rest of this section let $(u_0,u_1)\in\mathcal H^1\times L^2$ be radial. For $\kappa_*\le\kappa\le\kappa_e$ we have
\[
 \kappa_*+1-q_s=\frac{4-2s}{2d-2-s}>0,\qquad
 q_s<\kappa_*+1\le\kappa+1\le 2^* .
\]
By \eqref{orig:fixed-time}, $u_0\in L^{\kappa+1}$. Proposition~\ref{orig:prop-global} gives a global finite-energy solution $u$, which is radial by uniqueness.

\begin{proof}[Proof of Theorem~\ref{orig:thm-scattering} and the scattering assertion of Corollary~\ref{orig:ext-scattering}\,(i)]
We prove scattering and $u\in L^\kappa(\mathbb R;L^{2\kappa})$ for $\max\{2,\kappa_*\}<\kappa\le\kappa_e$. This includes the range of Theorem~\ref{orig:thm-scattering} since
\[
 \kappa_*-\left(1+\frac4{d-1}\right)
 =\frac{2[(d+1)s-2(d-1)]}{(d-1)(2d-2-s)},\qquad
 1+\frac4{d-1}\ge2.
\]
By Theorem~\ref{orig:thm-energy}\,(c),
\[
 \frac{1}{\kappa+1}\|u(t)\|_{\kappa+1}^{\kappa+1}
 \le\int_{\mathbb R^d}e'(x,t)\,dx\longrightarrow0
 \quad(t\to+\infty).
\]
Thus $\sup_{t\ge T}\|u(t)\|_{\kappa+1}\to0$ as $T\to\infty$. With $(\widetilde p,\widetilde q)=(\infty,\kappa+1)$, the condition on the exponents in Lemma~\ref{orig:lem-abstract} reduces to
\[
 \zeta=p<\kappa,\qquad \frac12=\frac pq+\frac{\kappa-p}{\kappa+1}.
\]
In the reciprocal coordinates of Figure~\ref{orig:region}, let
\[
 Q=\left(0,\frac1{\kappa+1}\right),\qquad
 P_\kappa=\left(\frac1\kappa,\frac1{2\kappa}\right).
\]
Here $Q$ corresponds to $\sup_{t\ge T}\|u(t)\|_{\kappa+1}$, which tends to zero as $T\to\infty$, and $P_\kappa$ to the norm $\|u\|_{L^\kappa([T,\infty);L^{2\kappa})}$ we wish to bound. The exponent conditions place $(1/p,1/q)$ on the ray from $Q$ through $P_\kappa$, strictly beyond $P_\kappa$. For $\epsilon>0$ let
\[
 P=\left(\frac1p,\frac1q\right)=P_\kappa+\epsilon(P_\kappa-Q).
\]
Then
\[
 p=\frac{\kappa}{1+\epsilon},\qquad
 P_\kappa=\frac p\kappa P+\left(1-\frac p\kappa\right)Q,
\]
and
\[
 \frac1p+\frac dq-\frac{d-2}{2}
 =\frac{d+2-(d-2)\kappa}{2\kappa}
 \left(1+\frac{\epsilon}{\kappa+1}\right)\ge0.
\]
At $P_\kappa$ we have
\[
 \frac1\kappa<\frac12,\qquad
 \frac2\kappa+\frac{2d-2+s}{2\kappa}
 =\frac{2d+2+s}{2\kappa}<d-1-\frac s2 .
\]
Both inequalities remain strict at $P$ for sufficiently small $\epsilon>0$. Hence $P$ lies in the interior of the region in Theorem~\ref{orig:thm-linear} if $\kappa<\kappa_e$ and on $AD'$ if $\kappa=\kappa_e$. Lemma~\ref{orig:lem-abstract} and time reversal now give $F(u)\in L^1(\mathbb R;L^2)$ and scattering in both time directions.
\end{proof}

\subsection{Quantitative spacetime bounds and endpoint scattering}\label{orig:scattering-bounds}
In applying Lemma~\ref{orig:lem-abstract} to Corollary~\ref{orig:ext-scattering}\,(i), we chose $T$ so that $\sup_{t\ge T}\|u(t)\|_{\kappa+1}$ was sufficiently small. This choice depends on $u$, and the argument does not bound $\int_0^T\|u(t)\|_{2\kappa}^\kappa\,dt$ in terms of $E$ alone. We now prove
\[
 \int_{\mathbb R}\|u(t)\|_{2\kappa}^\kappa\,dt\lesssim_{d,s,\kappa} E^{\kappa/2}
\]
in the ranges of Corollary~\ref{orig:ext-scattering} with $\kappa<\kappa_e$ or $(d,\kappa)=(4,3)$. This bound also yields scattering in cases~(ii) and~(iii). In both cases $P_\kappa$ lies in the region of Theorem~\ref{orig:thm-linear}. With $Q$ as in Section~\ref{orig:scattering-interpolation}, the ray from $Q$ through $P_\kappa$ leaves this region immediately beyond $P_\kappa$. Indeed, for $P=P_\kappa+\epsilon(P_\kappa-Q)$ with $\epsilon>0$,
\[
\begin{aligned}
 \frac1p&=\frac{1+\epsilon}{2}>\frac12
 &&\text{in case~(ii)},\\
 \frac2p+\frac{2d-2+s}{q}
 &=d-1-\frac s2+\epsilon\,\frac{2-s}{\kappa+1}>d-1-\frac s2
 &&\text{in case~(iii)}.
\end{aligned}
\]

\paragraph{Estimates on dyadic annuli.}
Assume $2\le\kappa<\kappa_e$ and $\kappa>\kappa_*$. Write $r=|x|$ and recall the annuli $A_R=\{R<|x|<2R\}$ and $A_R^*=\{R/2<|x|<4R\}$. For almost every $t$,
\[
 \|u(t)\|_{2\kappa}^{\kappa}
 =\left(\sum_{R\in 2^{\mathbb Z}}\|u(t)\|_{L^{2\kappa}(A_R)}^{2\kappa}\right)^{1/2}
 \le \sum_{R\in 2^{\mathbb Z}}\|u(t)\|_{L^{2\kappa}(A_R)}^\kappa .
\]
By Corollary~\ref{orig:discrete} we have
\[
 \int_{\mathbb R}\int_{|x|<R}e(x,t)\,dx\,dt\lesssim RE,\qquad R>0.
\]

Let $R=2^{-j}$ with $j\ge1$. For fixed $t$, the radial profile $r\mapsto u(r,t)$ belongs to $H^1((R,2))$. Averaging over $1<\rho<2$, we obtain for almost every $r\in(R,2R)$
\[
 u(r,t)=\int_1^2 u(\rho,t)\,d\rho
       -\int_1^2\int_r^\rho (\partial_r u)(\sigma,t)\,d\sigma\,d\rho .
\]
Since $2R\le1$ and $V\sim1$ on $A_1$,
\[
\begin{aligned}
 \|u(t)\|_{L^\infty(A_R)}
 &\le \int_1^2 |u(\rho,t)|\,d\rho
      +\sum_{m=0}^j\int_{2^{-m}}^{2^{1-m}}|\partial_r u(\rho,t)|\,d\rho\\
 &\lesssim \|V^{1/2}u(t)\|_{L^2(A_1)}
      +\sum_{m=0}^j \left(\int_{2^{-m}}^{2^{1-m}}\rho^{1-d}\,d\rho\right)^{1/2}\|\nabla u(t)\|_{L^2(A_{2^{-m}})} .
\end{aligned}
\]
The local energy bound then gives
\[
\begin{aligned}
 \|u\|_{L^2(\mathbb R;L^\infty(A_R))}
 &\lesssim E^{1/2}+\sum_{m=0}^j(2^{-m})^{(2-d)/2}(2^{-m}E)^{1/2}\\
 &\lesssim E^{1/2}\left(1+\sum_{m=0}^j(2^{-m})^{(3-d)/2}\right)
 \lesssim (1+j)R^{(3-d)/2}E^{1/2}.
\end{aligned}
\]
By \eqref{orig:2.1}, $\|u(t)\|_{L^\infty(A_R)}\lesssim R^{-(d-2)/2}E^{1/2}$. Thus
\[
\begin{aligned}
 \int_{\mathbb R}\|u(t)\|_{L^{2\kappa}(A_R)}^\kappa\,dt
 &\lesssim R^{d/2}\big(R^{-(d-2)/2} E^{1/2}\big)^{\kappa-2}
           \int_{\mathbb R}\|u(t)\|_{L^\infty(A_R)}^2\,dt\\
 &\lesssim (1+j)^2 R^{[d+2-(d-2)\kappa]/2}E^{\kappa/2}.
\end{aligned}
\]
The sum over $j\ge1$ converges since $\kappa<\kappa_e$.

For $R=2^j$ with $j\ge0$ let $e_R(t)=\int_{A_R^*}e(x,t)\,dx$. The proof of \eqref{orig:annular-bound} uses only the gradient and potential energies on $A_R^*$, both controlled by $e_R(t)$. Taking $q=2\kappa$ gives
\[
 \|u(t)\|_{L^{2\kappa}(A_R)}^2
 \lesssim R^{-\frac{2d-2-s}{2}+\frac{2d-2+s}{2\kappa}}e_R(t).
\]
Using $e_R(t)\le E$ and $\int_{\mathbb R} e_R(t)\,dt\lesssim RE$, we obtain
\[
\begin{aligned}
 \int_{\mathbb R}\|u(t)\|_{L^{2\kappa}(A_R)}^\kappa\,dt
 &\lesssim R^{[2d-2+s-\kappa(2d-2-s)]/4} E^{(\kappa-2)/2}
           \int_{\mathbb R}e_R(t)\,dt\\
 &\lesssim R^{-(2d-2-s)(\kappa-\kappa_*)/4}E^{\kappa/2}.
\end{aligned}
\]
The sum over $j\ge0$ converges since $\kappa>\kappa_*$. Summing the time integrals over all dyadic annuli and applying Tonelli's theorem, we obtain
\[
 \|F(u)\|_{L^1(\mathbb R;L^2)}
 =\int_{\mathbb R}\|u(t)\|_{2\kappa}^\kappa\,dt
 \lesssim_{d,s,\kappa} E^{\kappa/2}.
\]
This proves the quantitative bound in case~(i) for $\kappa<\kappa_e$.

\paragraph{The quadratic equation in $d=4$ and $d=5$.}
For $\kappa=2$ the condition $\kappa>\kappa_*$ is equivalent to $3s<2d-6$. Hence
\[
 \int_{\mathbb R}\|u(t)\|_4^2\,dt\lesssim_{d,s} E
 \qquad\text{for}\quad
 \begin{cases}
 0<s<2/3 & (d=4),\\
 0<s<4/3 & (d=5).
 \end{cases}
\]
This gives scattering in both time directions in case~(ii).

\paragraph{The lower endpoint in $d=3$.}
In case~(iii), $\kappa=\kappa_*$ and the power of $R$ in the exterior estimate vanishes. For $1\le s<3/2$ we have
\[
 \frac2\kappa+\frac{4+s}{2\kappa}=2-\frac s2,\qquad
 \kappa-p_*=\frac{8+s}{4-s}-\frac{5+s}{2}
 =\frac{(s-1)(s+4)}{2(4-s)}\ge0.
\]
Thus \eqref{orig:allscale} applies with $(p,q)=(\kappa,2\kappa)$, including $p=p_*$ when $s=1$. Integrating in time and using Lemma~\ref{orig:morawetz}, we obtain
\[
 \int_{\mathbb R}\|u(t)\|_{2\kappa}^{\kappa}\,dt
 \lesssim_s \sup_{t\in\mathbb R}\|u(t)\|_{\mathcal H^1}^{\kappa-2}
 \int_{\mathbb R}\int_{\mathbb R^3}\frac{|u(x,t)|^2}{|x|^{1+s}}\,dx\,dt
 \lesssim_s E^{\kappa/2}.
\]
The Duhamel formula gives scattering in both time directions. This completes the proof of Corollary~\ref{orig:ext-scattering}.

\begin{remark}\label{rem:quadratic-cubic}
At $(d,s)=(4,2/3)$ and $(5,4/3)$ we have $\kappa_*=2$. For $\kappa=2$ the exterior bound has no decay in $R$, and the linear estimate \eqref{orig:corner} at $q_D=4$ has a logarithmic loss. These estimates do not imply scattering at either endpoint.

For the cubic equation in $d=3$ with $s=1$ and in $d=4$ with $0<s<3/2$, we have $M(x,t)\ge |u(x,t)|^2/(4|x|^{d-1})$. By \eqref{orig:weighted-p} with $(p,q)=(3,6)$ and Lemma~\ref{orig:morawetz},
\begin{equation}\label{orig:cubic-spacetime}
 \int_{\mathbb R}\|u(t)\|_6^3\,dt
 \lesssim E^{1/2}\int_{\mathbb R}\int_{\mathbb R^d}\frac{|u(x,t)|^2}{|x|^{d-1}}\,dx\,dt
 \lesssim E^{3/2}.
\end{equation}
This recovers \eqref{orig:coulomb-36} in $d=3$ and gives the energy-critical bound in $d=4$.
\end{remark}

\paragraph{Scattering without the weighted energy condition.}
For the cubic Coulomb equation in $d=3$, the following data illustrate the improvement over Li, Luo and Shen~\cite[Proposition~8.3]{r23}. Take $u_0=0$ and a smooth radial $u_1$ with
\[
 u_1(r)=0\quad (r<\mathrm e),\qquad u_1(r)=\frac{1}{r^{3/2}\log r}\quad (r>\mathrm e^2).
\]
Then $e(x,0)=\tfrac12|u_1(x)|^2$. For every $\gamma>0$,
\[
\begin{aligned}
 \int_{|x|>\mathrm e^2}|u_1(x)|^2\,dx
 &\sim\int_{\mathrm e^2}^\infty\frac{dr}{r\log^2 r}<\infty,\\
 \int_{\mathrm e^2<|x|<R}|x|^\gamma|u_1(x)|^2\,dx
 &\sim\int_{\mathrm e^2}^R\frac{r^{\gamma-1}}{\log^2 r}\,dr\longrightarrow\infty\qquad (R\to\infty).
\end{aligned}
\]
Thus the weighted energy is infinite for every $\gamma>0$. The solution satisfies \eqref{orig:cubic-spacetime} and scatters in both time directions.

\section{Appendix A. Morawetz identity}\label{orig:morawetz-appendix}
In this appendix we prove the Morawetz identity used in Remark~\ref{orig:moridentity} and compute the flux at $x=0$ in Proposition~\ref{orig:flux}.

\begin{proposition}\label{orig:fixed-morawetz}
Let $u$ be a solution of \eqref{orig:main-equation} as in Theorem~\ref{orig:thm-energy}. Write $r=|x|$. For $R>0$, let
\begin{equation}\label{orig:eq61}
 \psi_R(r)=\min\{r/R,1\},\qquad
 \mathcal E_R[u](t)=\int_{\mathbb R^d}\psi_R(r)\,(\partial_t u)\mathbf{L}u\,dx .
\end{equation}
For $t_1<t_2$ we have
\[
\begin{aligned}
 &\frac1{2R}\int_{t_1}^{t_2}\!\int_{r<R}
 \left(|\nabla u|^2+|\partial_t u|^2
 +(s-1)\frac{|u|^2}{r^s}
 +\eta\frac{(d-1)(\kappa-1)-2}{\kappa+1}|u|^{\kappa+1}\right)dx\,dt\\
 &\quad+\frac{d-1}{4R^2}\int_{t_1}^{t_2}\!\int_{r=R}|u|^2\,d\sigma_R\,dt
 +2\int_{t_1}^{t_2}\!\int_{r>R}M(x,t)\,dx\,dt\\
 &=\mathcal E_R[u](t_1)-\mathcal E_R[u](t_2)\le 2E ,
\end{aligned}
\]
where $d\sigma_R$ denotes surface measure on $r=R$. We omit the nonlinear terms when $\eta=0$.
\end{proposition}

\begin{proof}
Let $I=[t_1,t_2]$. We first derive a multiplier identity for smooth solutions of
\[
 \partial_t^2 w-\Delta w=f
\]
with compact spatial support on $I$. We shall use this identity for the smooth approximations $u^{(n)}$ constructed below and for their differences $u^{(n)}-u^{(m)}$. By \eqref{orig:eq61},
\[
 \psi_R \mathbf{L}w=
 \begin{cases}
 (x\cdot\nabla w+\frac{d-1}{2}w)/R,&r<R,\\
 \partial_r w+\frac{d-1}{2r}w,&r>R .
 \end{cases}
\]
For a related multiplier, see Perthame and Vega~\cite{r35}. Repeating the calculation in \eqref{orig:divdiff} with $\partial_t^2w-\Delta w=f$, we obtain, for $r>0$,
\[
\begin{aligned}
 &-\partial_t\big((\partial_t w)\mathbf{L}w\big)
 +\nabla\cdot\left[\not\!\nabla w\,\mathbf{L}w
 +\frac{x}{2r}\left(|\mathbf{L}w|^2+|\partial_t w|^2-|\not\!\nabla w|^2
                  -\frac{(d-1)(d-3)}{4r^2}|w|^2\right)\right]\\
 &\qquad=-f \mathbf{L}w+\frac{|\not\!\nabla w|^2}{r}
                 +\frac{(d-1)(d-3)}{4r^3}|w|^2 .
\end{aligned}
\]
For $0<\varepsilon<R$, we multiply this identity by $\psi_R$ and integrate in $x$ over $\varepsilon<r<R$ and $r>R$. The boundary terms at $r=R$ cancel by continuity of $\psi_R$. At $r=\varepsilon$ the boundary term is $O_{w,I}(\varepsilon^{d-2}/R)$ since $\psi_R(\varepsilon)=\varepsilon/R$ and $\mathbf{L}w=O_{w,I}(1/r)$ near zero. Using $\nabla\psi_R=\mathbf 1_{\{r<R\}}x/(Rr)$ and letting $\varepsilon\downarrow0$, we obtain
\[
\begin{aligned}
 &-\frac{d}{dt}\mathcal E_R[w](t)+\int_{\mathbb R^d} f\psi_R \mathbf{L}w\,dx\\
 &=\frac1{2R}\int_{r<R}\left(|\mathbf{L}w|^2+|\partial_t w|^2+|\not\!\nabla w|^2
                         +\frac{(d-1)(d-3)}{4r^2}|w|^2\right)dx\\
 &\quad+\int_{r>R}\left(\frac{|\not\!\nabla w|^2}{r}
                       +\frac{(d-1)(d-3)}{4r^3}|w|^2\right)dx .
\end{aligned}
\]
By Lemma~\ref{orig:radial-L},
\[
 \int_{r<R}\left(|\mathbf{L}w|^2+\frac{(d-1)(d-3)}{4r^2}|w|^2\right)dx
 =\int_{r<R}|\partial_r w|^2\,dx+\frac{d-1}{2R}\int_{r=R}|w|^2\,d\sigma_R .
\]
Using $|\nabla w|^2=|\partial_r w|^2+|\not\!\nabla w|^2$ and integrating over $I$, we obtain
\begin{equation}\label{orig:eq62}
\begin{aligned}
 &\frac1{2R}\int_{t_1}^{t_2}\!\int_{r<R}(|\nabla w|^2+|\partial_t w|^2)\,dx\,dt
   +\frac{d-1}{4R^2}\int_{t_1}^{t_2}\!\int_{r=R}|w|^2\,d\sigma_R\,dt\\
 &\quad+\int_{t_1}^{t_2}\!\int_{r>R}
 \left(\frac{|\not\!\nabla w|^2}{r}+\frac{(d-1)(d-3)}{4r^3}|w|^2\right)dx\,dt\\
 &=\mathcal E_R[w](t_1)-\mathcal E_R[w](t_2)
       +\int_{t_1}^{t_2}\!\int_{\mathbb R^d} f\psi_R \mathbf{L}w\,dx\,dt .
\end{aligned}
\end{equation}

Since $e_--e_+=(\partial_t u)\mathbf L u$ and $E_-(t)+E_+(t)=E$, we have
\begin{equation}\label{orig:eq63}
 E\pm\mathcal E_R[u](t)
 =\int_{\mathbb R^d}\big((1\pm\psi_R)e_-+(1\mp\psi_R)e_+\big)(x,t)\,dx\ge0 .
\end{equation}

To justify \eqref{orig:eq62} for $u$, we write \eqref{orig:main-equation} as
\[
 \partial_t^2 u-\Delta u=f,\qquad f=-Vu-\eta F(u),\qquad V(x)=|x|^{-s}.
\]
For $\eta=1$ we have $F(u)\in L^1(I;L^2)$ by assumption. The local estimate in Section~2 gives $Vu\in L^1(I;L^2)$ for $\eta=0,1$. Choose $u_{0,n},u_{1,n}\in C_c^\infty(\mathbb R^d)$ and $f_n\in C_c^\infty(\mathbb R^d\times(t_1,t_2))$ such that
\[
 (u_{0,n},u_{1,n})\to (u,\partial_t u)(t_1)
     \quad\text{in }\dot H^1\times L^2,\qquad
 f_n\to f\quad\text{in }L^1(I;L^2).
\]
Let $u^{(n)}$ solve
\[
 \partial_t^2u^{(n)}-\Delta u^{(n)}=f_n,\qquad
 (u^{(n)},\partial_t u^{(n)})(t_1)=(u_{0,n},u_{1,n}).
\]
The energy estimate for $u^{(n)}-u$ gives
\[
 (u^{(n)},\partial_t u^{(n)})\longrightarrow(u,\partial_t u)
 \quad\text{in }C(I;\dot H^1\times L^2).
\]
For $g\in\dot H^1$, Lemma~\ref{orig:radial-L} and Hardy's inequality give
\[
 \|\psi_R \mathbf{L}g\|_2\le\|\partial_r g\|_2,\qquad
 \frac1R\int_{r=R}|g|^2\,d\sigma_R
 +\int_{r>R}\frac{R|g|^2}{r^3}\,dx
 \lesssim_d\|\nabla g\|_2^2 .
\]
Apply \eqref{orig:eq62} to $w=u^{(n)}$ and $f=f_n$. For fixed $R>0$, the bounds above with $g=u^{(n)}(t)-u(t)$ give convergence of the integrals on the left and of $\mathcal E_R[u^{(n)}](t_i)$ for $i=1,2$. Since $\psi_R \mathbf{L}u^{(n)}\to\psi_R \mathbf{L}u$ in $C(I;L^2)$ and $f_n\to f$ in $L^1(I;L^2)$,
\[
 \int_{t_1}^{t_2}\!\int_{\mathbb R^d} f_n\psi_R \mathbf{L}u^{(n)}\,dx\,dt
 \longrightarrow -\int_{t_1}^{t_2}\!\int_{\mathbb R^d} (Vu+\eta F(u))\psi_R \mathbf{L}u\,dx\,dt .
\]

For almost every $t\in I$, we use $\mathbf{L}u=\partial_r u+\frac{d-1}{2r}u$ and integrate by parts in $r$ to obtain
\[
\begin{aligned}
 &\int_{\mathbb R^d}(Vu+\eta F(u))\psi_R \mathbf{L}u\,dx\\
 &=\int_{\mathbb R^d}\psi_R\left(
 \frac V2\partial_r |u|^2+\frac{\eta}{\kappa+1}\partial_r |u|^{\kappa+1}
 +\frac{d-1}{2r}\big(V|u|^2+\eta |u|^{\kappa+1}\big)\right)dx\\
 &=\frac12\int_{\mathbb R^d}
   \left(\frac{s\psi_R}{r}-\partial_r\psi_R\right)V|u|^2\,dx
 +\frac{\eta}{\kappa+1}\int_{\mathbb R^d}
   \left(\frac{(d-1)(\kappa-1)\psi_R}{2r}-\partial_r\psi_R\right)|u|^{\kappa+1}\,dx .
\end{aligned}
\]
Here $\nabla\cdot(\psi_R x/r)=\partial_r\psi_R+(d-1)\psi_R/r$. For $\eta=1$, truncating $u$ gives $\partial_r(|u|^{\kappa+1})=(\kappa+1)F(u)\partial_r u$ since $F(u)\nabla u\in L^1(\mathbb R^d\times I)$. To justify the integration by parts, we take $2\varepsilon<R<N$ and insert a radial cutoff $\chi$ supported in $\{\varepsilon<r<2N\}$, equal to one on $\{2\varepsilon<r<N\}$, with $|\partial_r\chi|\lesssim 1/r$. Since $\psi_R=r/R$ near zero,
\[
 \int_{t_1}^{t_2}\!\int_{\mathbb R^d}\psi_R|\partial_r\chi|e\,dx\,dt
 \lesssim \frac1R\int_{t_1}^{t_2}\!\int_{r<2\varepsilon}e\,dx\,dt
 +\frac1N\int_{t_1}^{t_2}\!\int_{r>N}e\,dx\,dt
 \longrightarrow0\qquad(\varepsilon\downarrow0,\ N\to\infty).
\]
In \eqref{orig:eq62} with $w=u$ and $f=-Vu-\eta F(u)$, we now use $\psi_R=r/R$ on $r<R$ and $\psi_R=1$ on $r>R$. This gives the asserted identity, with integrand $2M$ on $r>R$. The upper bound follows from \eqref{orig:eq63}.
\end{proof}

\paragraph{The flux at the origin.}\label{orig:trace}
Let $\Sigma_\rho$ and $I=[T_1,T_2]$ be as in the proof of Proposition~\ref{orig:flux}, and let $u^{(n)},f_n$ be as in the proof of Proposition~\ref{orig:fixed-morawetz}. Applying \eqref{orig:eq62} to $w(x+y,t)$ and using Lemma~\ref{orig:radial-L} and the energy estimate, we obtain, for $y\in\mathbb R^d$ and $R>0$,
\begin{equation}\label{orig:eq64}
\begin{aligned}
 &\frac1R\int_I\!\int_{|x-y|<R}(|\nabla w|^2+|\partial_t w|^2)\,dx\,dt
 +\frac1{R^2}\int_I\!\int_{|x-y|=R}|w|^2\,d\sigma\,dt\\
 &\qquad\lesssim_d
 \left(\|(w,\partial_t w)(T_1)\|_{\dot H^1\times L^2}+\|f\|_{L^1(I;L^2)}\right)^2 .
\end{aligned}
\end{equation}

When $d=3$, the surface term in \eqref{orig:eq64} tends to $4\pi\|w(y,\cdot)\|_{L^2(I)}^2$ as $R\downarrow0$. For the trace estimate, see also Li, Luo and Shen~\cite[Remark~3.9]{r23}.
Taking $w=u^{(n)}-u^{(m)}$ and $f=f_n-f_m$, we obtain
\[
 \sup_{y\in\mathbb R^3}\|u^{(n)}(y,\cdot)-u^{(m)}(y,\cdot)\|_{L^2(I)}
 \longrightarrow0\qquad(n,m\to\infty).
\]
Let $v\in C(\mathbb R^3;L^2(I))$ be the uniform limit of $u^{(n)}$. Since $u^{(n)}\to u$ in $C(I;\dot H^1)$, Sobolev embedding and uniqueness of the limit in $L^2_{\rm loc}(\mathbb R^3\times I)$ give $v(y)=u(y,\cdot)$ for a.e. $y$. We set
\[
 u(y,\cdot):=v(y)\quad(y\in\mathbb R^3),\qquad\text{so that}\qquad u(0,\cdot)=v(0)=\lim_{n\to\infty}u^{(n)}(0,\cdot)\quad\text{in }L^2(I).
\]

For $d\ge3$, taking $y=0$ and $w=u^{(n)}-u^{(m)}$ in \eqref{orig:eq64} and letting $m\to\infty$ for fixed $R$, we obtain
\[
 \sup_{R>0}\frac1{\sqrt R}\left(
 \|\nabla(u^{(n)}-u)\|_{L^2(B_R\times I)}
 +\|\partial_t(u^{(n)}-u)\|_{L^2(B_R\times I)}\right)
 \longrightarrow0\qquad(n\to\infty).
\]
For each $n$,
\[
 \frac1R\int_I\!\int_{r<R}(|\nabla u^{(n)}|^2+|\partial_t u^{(n)}|^2)\,dx\,dt
 \lesssim_{n,I} R^{d-1}\longrightarrow0\qquad(R\downarrow0).
\]
Letting $R\downarrow0$ and then $n\to\infty$, we obtain
\[
 \lim_{R\downarrow0}\frac1R\int_I\!\int_{r<R}
 (|\nabla u|^2+|\partial_t u|^2)\,dx\,dt=0 .
\]
Since $e'/r\le M/\mu$ by \eqref{orig:mu} and $M\in L^1$ by Remark~\ref{orig:moridentity},
\[
 \frac1R\int_I\!\int_{R<r<2R}
 (|\nabla u|^2+|\partial_t u|^2+e')\,dx\,dt\longrightarrow0 .
\]
By polar integration we may choose $\rho_j\downarrow0$ so that the flux formula holds on $\Omega\cap\{r\ge\rho_j\}$ and
\[
 \int_I\!\int_{r=\rho_j}(|\nabla u|^2+|\partial_t u|^2+e')\,d\sigma\,dt\longrightarrow0 .
\]

For $d\ge4$, $|u|^2/r^2\lesssim_d e'$, so $\|\mathbf L_\mp u\|_{L^2(\Sigma_{\rho_j})}\to0$.
For $d=3$,
\[
 \left\|\mathbf L_\mp u-\frac{u}{\rho_j}\right\|_{L^2(\Sigma_{\rho_j})}
 =\|\partial_r u\mp\partial_t u\|_{L^2(\Sigma_{\rho_j})}\longrightarrow0 .
\]
Since $u(\rho_j\omega,\cdot)\to u(0,\cdot)$ in $L^2(I)$ uniformly in $\omega$,
\[
 \int_{\Sigma_{\rho_j}}\frac{|u|^2}{4\rho_j^2}\,dS
 =\frac14\int_{\mathbb S^2}\!\int_{t_1+\sigma_1\rho_j}^{t_2+\sigma_2\rho_j}
 |u(\rho_j\omega,t)|^2\,dt\,d\omega
 \longrightarrow\pi\int_{t_1}^{t_2}|u(0,t)|^2\,dt .
\]
With $d\mathbf S=-(\vec x/\rho_j)\,dS$ on $\Sigma_{\rho_j}$,
\[
 \int_{\Sigma_{\rho_j}}\mathbf V_\pm\cdot d\mathbf S
 =\mp\int_{\Sigma_{\rho_j}}\left(\frac14|\mathbf L_\mp u|^2-\frac12 e'\right)dS
 \longrightarrow\begin{cases}
 \displaystyle\mp\pi\int_{t_1}^{t_2}|u(0,t)|^2\,dt,&d=3,\\[4pt]
 0,&d\ge4 .
 \end{cases}
\]

\section{Appendix B. Energy cannot concentrate}\label{orig:critical}
We complete the proof of Proposition~\ref{orig:prop-global} at the energy-critical power by showing that the energy cannot concentrate at a single point. Throughout this appendix $3\le d\le5$, $0<s<3/2$ and $\kappa=(d+2)/(d-2)$, so that $\kappa+1=2^*=2d/(d-2)$.
\begin{lemma}\label{orig:potential-nc}
Let $u$ be a strong solution of \eqref{orig:defocus} on its maximal interval of existence $I_{\max}$. If $T_*=\sup I_{\max}<\infty$, then for every $x_0\in\mathbb R^d$ we have
\begin{equation}\label{orig:eq71}
 \lim_{t\uparrow T_*}\int_{|x-x_0|\le T_*-t}
       \left(\frac{|u|^2}{2|x|^s}+\frac{d-2}{2d}|u|^{2d/(d-2)}\right)dx=0.
\end{equation}
\end{lemma}
\begin{proof}
Following Grillakis~\cite{r13}, we use the multiplier of Morawetz~\cite{r31}. Translate time so that $T_*=0$. Write $z=x-x_0$, $r=|z|$ and $V(x)=|x|^{-s}$. Fix $T<S<0$ in the lifespan of $u$ with $|T|<|x_0|/2$ if $x_0\ne0$. Let
\begin{align*}
 D_t&=\{x:r\le-t\},\qquad T\le t\le S,\\
 \Lambda(T,S)&=\{(x,t):T\le t\le S,\ r\le-t\},\\
 M_T^S&=\{(x,t):T\le t\le S,\ r=-t\}.
\end{align*}
Write
\[
 U=\frac12V|u|^2+\frac1{2^*}|u|^{2^*},\qquad e=\frac12(|\partial_t u|^2+|\nabla u|^2)+U.
\]
We first estimate $\int_{D_T}U(x,T)\,dx$ formally. We justify the calculation below by mollifying $u$ in $x$. Multiplication of \eqref{orig:defocus} by $t\partial_t u+z\cdot\nabla u+\frac{d-1}{2}u$ gives
\begin{equation}\label{orig:eq72}
 \partial_t Q-\operatorname{div}_x P
 =\left(V+\tfrac12 z\cdot\nabla V\right)|u|^2-\frac1d|u|^{2^*},
\end{equation}
where
\begin{align*}
 Q&=t e+\left(z\cdot\nabla u+\tfrac{d-1}{2}u\right)\partial_t u,\\
 P&=\left(t\partial_t u+z\cdot\nabla u+\tfrac{d-1}{2}u\right)\nabla u
    +\left(\tfrac12|\partial_t u|^2-\tfrac12|\nabla u|^2-U\right)z .
\end{align*}
The terms in $|\partial_t u|^2$ and $|\nabla u|^2$ cancel. The coefficients of $V|u|^2$ and $|u|^{2^*}$ are
\[
 \frac{d+1}{2}-\frac{d-1}{2}=1,\qquad
 \frac{d+1}{2^*}-\frac{d-1}{2}=-\frac1d .
\]
On $M_T^S$ the outward unit normal in $(x,t)$ coordinates is $(\omega,1)/\sqrt2$, where $\omega=z/r$. Integrating \eqref{orig:eq72} over $\Lambda(T,S)$ gives
\[
 \int_{D_S}Q\,dx+I_1+I_2
 =\iint_{\Lambda(T,S)}
 \left[\left(V+\tfrac12 z\cdot\nabla V\right)|u|^2-\frac1d|u|^{2^*}\right]dx\,dt ,
\]
where
\[
 I_1=-\int_{D_T}Q\,dx,\qquad
 I_2=\frac1{\sqrt2}\int_{M_T^S}(Q-\omega\cdot P)\,d\sigma .
\]

Since $V(x)=|x|^{-s}$ and $z=x-x_0$,
\[
 V+\tfrac12z\cdot\nabla V
 =\left(1-\frac s2\right)|x|^{-s}+\frac{s(x_0\cdot x)}{2|x|^{s+2}} .
\]
For $x_0=0$, Hardy's inequality gives
\begin{equation}\label{orig:eq73}
\begin{aligned}
 \iint_{\Lambda(T,S)}\left|V+\tfrac12z\cdot\nabla V\right||u|^2\,dx\,dt
 &\le\int_T^S |t|^{2-s}\int_{D_t}\frac{|u|^2}{|x|^2}\,dx\,dt\\
 &\lesssim_d E\int_T^S |t|^{2-s}\,dt\lesssim_{d,s}E|T|^{3-s}.
\end{aligned}
\end{equation}
If $x_0\ne0$, then $|x|\ge |x_0|-|T|>|x_0|/2$ on $\Lambda(T,S)$. Thus
\begin{equation}\label{orig:eq74}
\begin{aligned}
 \iint_{\Lambda(T,S)}\left|V+\tfrac12z\cdot\nabla V\right||u|^2\,dx\,dt
 &\lesssim_{s,x_0}\int_T^S |D_t|^{2/d}\|u(t)\|_{2^*}^2\,dt\\
 &\lesssim_{d,s,x_0} E\int_T^S |t|^2\,dt\lesssim_{d,s,x_0}E|T|^3.
\end{aligned}
\end{equation}
Parametrize $M_T^S$ by $(x,t)=(x_0+r\omega,-r)$, where $-S<r<-T$ and $\omega\in\mathbb S^{d-1}$. In integrals with respect to $d\mu=r^{d-1}dr\,d\omega$ we evaluate the integrands at these points. Since $\partial_r u=\omega\cdot\nabla u$ at fixed $t$,
\[
 \frac{d}{dr}u(x_0+r\omega,-r)=(\partial_r u-\partial_t u)(x_0+r\omega,-r).
\]
Integration by parts in $r$ gives
\[
 2\int u(\partial_r u-\partial_t u)\,d\mu
 =\int_{\partial D_T}|u|^2\,d\sigma-\int_{\partial D_S}|u|^2\,d\sigma
 -(d-1)\int\frac{|u|^2}{r}\,d\mu .
\]
Substituting $t=-r$ and $d\sigma=\sqrt2\,d\mu$ in $I_2$, we obtain
\begin{equation}\label{orig:eq75}
\begin{aligned}
 I_2&=-\int\left(r|\partial_r u-\partial_t u|^2+\frac{d-1}{2}u(\partial_r u-\partial_t u)\right)d\mu\\
    &=-\int r\left|\partial_r u-\partial_t u+\frac{d-1}{2r}u\right|^2\,d\mu
       +\frac{d-1}{4}\int_{\partial D_T}|u|^2\,d\sigma
       -\frac{d-1}{4}\int_{\partial D_S}|u|^2\,d\sigma .
\end{aligned}
\end{equation}
Writing $E(u;D_t)=\int_{D_t}e(x,t)\,dx$, we define the flux through $M_T^S$ by
\[
 \Phi(T,S)=E(u;D_T)-E(u;D_S).
\]
Integrating $\partial_t e=\operatorname{div}_x((\partial_t u)\nabla u)$ over $\Lambda(T,S)$ gives
\[
\begin{aligned}
 \Phi(T,S)
 &=\int_T^S\!\int_{\partial D_t}\big(e-\partial_t u\,\partial_r u\big)\,d\sigma\,dt\\
 &=\int\left(\tfrac12|\partial_r u-\partial_t u|^2
 +\tfrac12|\nabla u-\omega\partial_r u|^2+U\right)d\mu .
\end{aligned}
\]
In particular, $\int (|\partial_r u-\partial_t u|^2+|u|^{2^*})\,d\mu\lesssim_d\Phi(T,S)$.
By H\"older's inequality,
\[
\begin{aligned}
 \int\frac{|u|^2}{r}\,d\mu
 &\le \left(\int |u|^{2^*}\,d\mu\right)^{(d-2)/d}
       \left(\int r^{-d/2}\,d\mu\right)^{2/d}\\
 &\lesssim_d \Phi(T,S)^{(d-2)/d}
       \left(\int_{-S}^{-T} r^{d/2-1}\,dr\right)^{2/d}\\
 &\lesssim_d |T|\,\Phi(T,S)^{(d-2)/d}.
\end{aligned}
\]
Hence
\[
\begin{aligned}
 \int r\left|\partial_r u-\partial_t u+\frac{d-1}{2r}u\right|^2\,d\mu
 &\lesssim_d |T|\int|\partial_r u-\partial_t u|^2\,d\mu +\int\frac{|u|^2}{r}\,d\mu\\
 &\lesssim_d |T|\big(\Phi(T,S)+\Phi(T,S)^{(d-2)/d}\big).
\end{aligned}
\]
For $I_1$, integration of $\operatorname{div}(z|u|^2)$ over $D_T$ gives
\[
 2\int_{D_T}u\,z\cdot\nabla u\,dx
 =|T|\int_{\partial D_T}|u|^2\,d\sigma-d\int_{D_T}|u|^2\,dx .
\]
Completing the square in $\partial_t u$ and using $|z|\le |T|$, we obtain
\[
\begin{aligned}
 &I_1-|T|\int_{D_T}U\,dx+\frac{d-1}{4}\int_{\partial D_T}|u|^2\,d\sigma\\
 &\quad=\frac1{2|T|}\int_{D_T}
   \left|T\partial_t u+z\cdot\nabla u+\frac{d-1}{2}u\right|^2\,dx\\
 &\qquad+\frac1{2|T|}\int_{D_T}\left(T^2|\nabla u|^2-|z\cdot\nabla u|^2
                  +\frac{d^2-1}{4}|u|^2\right)dx\ge0 .
\end{aligned}
\]
The integrals over $\partial D_T$ cancel upon adding \eqref{orig:eq75}. Thus
\[
 I_1+I_2\ge |T|\int_{D_T}U\,dx
 -\int r\left|\partial_r u-\partial_t u+\frac{d-1}{2r}u\right|^2\,d\mu-\frac{d-1}{4}\int_{\partial D_S}|u|^2\,d\sigma .
\]
To estimate $\int_{D_S}Q\,dx$ and $\int_{\partial D_S}|u|^2\,d\sigma$, we first use Sobolev embedding,
\[
 \|u(S)\|_{L^2(D_S)}\le |D_S|^{1/d}\|u(S)\|_{2^*}
 \lesssim_d |S|\|\nabla u(S)\|_2 .
\]
Applying Lemma~\ref{orig:radial-L} to $u(x_0+\cdot,S)$ with $a=|S|$ and $b=\infty$, we obtain
\[
 \frac{d-1}{2|S|}\int_{\partial D_S}|u(x,S)|^2\,d\sigma
 \le\int_{|x-x_0|>|S|}|\nabla u(x,S)|^2\,dx.
\]
Since $|z|\le |S|$ on $D_S$,
\[
 \left|\int_{D_S}Q\,dx\right|
 +\frac{d-1}{4}\int_{\partial D_S}|u|^2\,d\sigma\lesssim_d |S|E .
\]
In the integral of \eqref{orig:eq72} over $\Lambda(T,S)$, we discard $-\frac1d\iint_{\Lambda(T,S)}|u|^{2^*}\,dx\,dt$ and apply \eqref{orig:eq73} or \eqref{orig:eq74} to obtain
\[
 |T|\int_{D_T}U\,dx\lesssim_{d,s,x_0}
 |T|\big(\Phi(T,S)+\Phi(T,S)^{(d-2)/d}\big)+|S|E
 +E\begin{cases}|T|^{3-s},&x_0=0,\\ |T|^3,&x_0\ne0.\end{cases}
\]

To justify this estimate on $I=[T,S]$, let $v=J_\varepsilon u$ as in Section~5.1. Then
\[
 \partial_t^2v-\Delta v+Vv+F(v)=G_\varepsilon,\qquad
 G_\varepsilon=Vv+F(v)-J_\varepsilon(Vu+F(u)).
\]
For $(p,q)$ as in Section~5.1, $v\to u$ in $L^p(I;L^q)\cap L^\kappa(I;L^{2\kappa})$.
Since $s<1+1/p$ and $\tfrac{p+1}{dp}+\tfrac1q=\tfrac12$,
\[
 \|V(v-u)\|_{L^1(I;L^2(D_T))}
 \le |I|^{1-1/p}\|V\|_{L^{dp/(p+1)}(D_T)}
      \|v-u\|_{L^p(I;L^q)}\longrightarrow0 .
\]
Thus $G_\varepsilon\to0$ in $L^1(I;L^2(D_T))$, as both $F(v)-F(u)$ and
$(1-J_\varepsilon)(Vu+F(u))$ tend to zero in $L^1(I;L^2)$.
Moreover,
\[
 \|\nabla(v-u)\|_{C(I;L^2)}+\|\partial_t(v-u)\|_{C(I;L^2)}\longrightarrow0 .
\]
By Sobolev embedding and $V\in L^{d/2}(D_T)$, the densities $e(v)$ and $U(v)$ converge to $e$ and $U$ in $C(I;L^1(D_T))$.

Since $u\in C(I;L^{2^*})$ and $V\in L^{d/2}_{\rm loc}$, we have
\[
 Vu,\ F(u)\in C(I;L^{2d/(d+2)}_{\rm loc}).
\]
Hence, for fixed $\varepsilon>0$,
\[
 \partial_t^2v=\Delta v-J_\varepsilon(Vu+F(u))\in C(I;C^\infty(\mathbb R^d)),
\]
so that $v\in C^2(I;C^\infty(\mathbb R^d))$.
If $x_0=0$, we first integrate the multiplier and local energy identities over $\Lambda(T,S)\cap\{|x|>\rho\}$, $0<\rho<|S|$. Since $z=x$, the boundary terms on $|x|=\rho$ are $O_{\varepsilon,I}(\rho^{d-1}+\rho^{d-s})$ and vanish as $\rho\downarrow0$. If $x_0\ne0$, the cone stays away from the origin.
The extra term in the integral of \eqref{orig:eq72} satisfies
\[
 \left|\iint_{\Lambda(T,S)}G_\varepsilon
 \left(t\partial_t v+z\cdot\nabla v+\tfrac{d-1}{2}v\right)dx\,dt\right|
 \lesssim_d |T|E^{1/2}\|G_\varepsilon\|_{L^1(I;L^2(D_T))}.
\]
By the local energy identity, the flux of $v$ through $M_T^S$ is
\[
 \int_{D_T}e(v)(T)\,dx-\int_{D_S}e(v)(S)\,dx
 +\iint_{\Lambda(T,S)}G_\varepsilon\partial_t v\,dx\,dt
 \longrightarrow\Phi(T,S)\ge0 .
\]
Since $\|\nabla v(t)\|_2\le\|\nabla u(t)\|_2$, the bounds in \eqref{orig:eq73} and \eqref{orig:eq74} also hold for $v$. Letting $\varepsilon\downarrow0$ in the estimate for $v$ proves the asserted bound for $|T|\int_{D_T}U\,dx$.

Since $E(u;D_t)$ is nonnegative and nonincreasing,
\[
 \lim_{S\uparrow0}\Phi(T,S)
 =E(u;D_T)-\lim_{t\uparrow0}E(u;D_t)
 \longrightarrow0\qquad(T\uparrow0).
\]
Dividing the estimate by $|T|$ and letting $S\uparrow0$ at fixed $T$ and then $T\uparrow0$, we obtain
\begin{equation}\label{orig:eq76}
 \int_{D_T}\left(\frac{|u|^2}{2|x|^s}+\frac{d-2}{2d}|u|^{2d/(d-2)}\right)dx\longrightarrow0
 \qquad(T\uparrow0).
\end{equation}
\end{proof}

\begin{remark}\label{orig:cone-energy-law}
Let $u$ be a strong solution of \eqref{orig:defocus} on $[t_0,T_*)$, with $T_*<\infty$. For $x_0\in\mathbb R^d$, $\delta\ge0$ and $t_0<t_1<T_*$, time translation and reversal in \eqref{orig:expanding} give
\[
 \int_{|x-x_0|<\delta+T_*-t_1} e(x,t_1)\,dx
 \le\int_{|x-x_0|<\delta+T_*-t_0} e(x,t_0)\,dx .
\]
For energy solutions we define the flux through $|x-x_0|=\delta+T_*-t$, $t_0<t<t_1$, as the decrease of $\int_{|x-x_0|<\delta+T_*-t}e(x,t)\,dx$ from $t_0$ to $t_1$. For smooth solutions the flux density with respect to $d\sigma_{\partial B(x_0,\delta+T_*-t)}\,dt$ is
\[
 e-\partial_t u\,\partial_r u
 =\tfrac12|\partial_r u-\partial_t u|^2
   +\tfrac12|\nabla u-\omega\partial_r u|^2+U,\qquad
 \omega=\frac{x-x_0}{|x-x_0|},\quad \partial_r u=\omega\cdot\nabla u.
\]
Since $\int_{|x-x_0|<\delta+T_*-t} e(x,t)\,dx$ is nonnegative and nonincreasing in $t$, it has a finite limit as $t\uparrow T_*$. Thus the flux between $t_0$ and $T_*$ tends to zero as $t_0\uparrow T_*$.
\end{remark}

\paragraph{Global well-posedness.}
At $\kappa=\kappa_e$, suppose that $I_{\max}$ has a finite right endpoint, which we translate to $t=0$. Fix $x_0\in\mathbb R^d$ and let $D_t=B(x_0,-t)$. By \eqref{orig:eq76},
\[
 \delta_T=\sup_{T\le t<0}\|u(t)\|_{L^{2^*}(D_t)}\longrightarrow0\qquad(T\uparrow0).
\]
For $-1<T<0$ in the lifespan of $u$, let
\[
 (\partial_t^2+H_s)v=-\mathbf1_{D_t}F(u),\qquad
 (v,\partial_t v)(T)=(u,\partial_t u)(T).
\]
By finite propagation, $v=u$ in $D_t$ for $T\le t<0$. For $(p,q)$ as in Section~5.1,
$\tfrac pq+\tfrac{\kappa-p}{2^*}=\tfrac12$. Thus H\"older's inequality and the local linear estimate give, for $T\le S<0$,
\[
 \begin{aligned}
 Y(S)&:=\int_T^S\|F(u(t))\|_{L^2(D_t)}\,dt\\
 &\le\delta_T^{\kappa-p}\|v\|_{L^p([T,S];L^q)}^p
 \le\delta_T^{\kappa-p}\big[C(E^{1/2}+Y(S))\big]^p .
 \end{aligned}
\]
Here $C$ depends only on $d$ and $s$. Choose $T$ so close to zero that $\delta_T^{\kappa-p}[C(E^{1/2}+1)]^p<1$.
Since $Y(T)=0$, continuity gives $Y(S)<1$ throughout $[T,0)$.
By the Duhamel formula, $(v,\partial_t v)$ has a limit in $\mathcal H^1\times L^2$ at zero. Hence $e(v)(t)$ converges in $L^1$ and
\[
 \int_{D_t}e(x,t)\,dx=\int_{D_t}e(v)(x,t)\,dx\longrightarrow0\qquad(t\uparrow0).
\]

For the localization step, we adapt the proof of Kenig~\cite[Lemma~6.6]{kenig-perturbation}.
Let $T_0$ be as in Lemma~\ref{orig:lem-local}\,(ii). For any $\varepsilon>0$, choose $0<R<\min\{1,T_0\}$ and then $0<\delta<R/2$ so that
\[
 B=B(x_0,R+\delta),\qquad \int_B e(x,-R)\,dx<\varepsilon .
\]
By scaling an $H^1$ extension from the unit ball, extend $u(-R)|_B$ to $\widetilde u_0$ supported in $2B$. Set $\widetilde u_1=\mathbf1_B\partial_t u(-R)$. By Sobolev embedding and $\|V\|_{L^{d/2}(2B)}\lesssim_{d,s} R^{2-s}$,
\[
 \begin{aligned}
 \|\nabla\widetilde u_0\|_2+\|\widetilde u_0\|_{2^*}
 &\lesssim_d\|\nabla u(-R)\|_{L^2(B)}+\|u(-R)\|_{L^{2^*}(B)},\\
 \|V^{1/2}\widetilde u_0\|_2&\lesssim_{d,s}R^{1-s/2}\|\widetilde u_0\|_{2^*}.
 \end{aligned}
\]
For $\varepsilon$ sufficiently small, Lemma~\ref{orig:lem-local}\,(ii) gives a solution with these data at $-R$ extending past zero. It agrees with $u$ on $B(x_0,\delta)$ for $-R<t<0$ by finite propagation.

Likewise, at a fixed $t_1\in I_{\max}\cap(-T_0,0)$ the data $(1-\chi_M)(u,\partial_t u)(t_1)$ tend to zero in $\mathcal H^1\times L^2$ by Section~1.1. For large $M$ the resulting solution agrees with $u$ on $|x|>2M-t_1$ for $t_1<t<0$ and extends past zero. Covering $\overline B(0,2M-t_1)$ by finitely many of the balls $B(x_0,\delta)$, we obtain $F(u)\in L^1((-\sigma,0);L^2)$ for some $\sigma>0$. The Duhamel formula gives a limit of $(u,\partial_t u)$ in $\mathcal H^1\times L^2$ at zero. Lemma~\ref{orig:lem-local} then extends $u$ past zero, contradicting maximality. Time reversal rules out a finite left endpoint and completes the proof of Proposition~\ref{orig:prop-global}.

\section*{Acknowledgement}
The first author is supported by the National Natural Science Foundation of China (Grant No.~124B2013).

\section*{AI use statement}
We first adapted the method of our earlier work with Shen~\cite{r23} to obtain analogous radial Strichartz estimates for inverse-power potentials. We then proposed using local energy estimates to enlarge the range of exponents. We asked OpenAI's ChatGPT (GPT-6 Pro) to test this idea. Using our approach, it worked out the $L^3_tL^6_x$ estimate for the cubic Coulomb equation in $d=3$. It also suggested how to simplify our proof of the Strichartz estimates and extend the range along $BD$ from $C$ to $C_*$ (see Figure~\ref{orig:region}). Our original proof treated the triangles $ADD'$ and $ABD$ separately. The decay on exterior annuli gives the $p=2$ estimates on $[D',D)$ after summation, so we can cover the whole interior by interpolation with the estimates on $AB$.

We incorporated these suggestions into our proof of Theorem~\ref{orig:thm-linear}. We then proved the quantitative spacetime bounds in Section~\ref{orig:scattering-bounds} for $3\le d\le5$. In $d=3$ these bounds yield the endpoint scattering result in Corollary~\ref{orig:ext-scattering}\,(iii).
We also used ChatGPT and Codex to check our proofs and improve the English statements. We take full responsibility for the contents of this paper.

\end{document}